\documentclass[11pt]{amsart}

\usepackage[utf8]{inputenc}
\usepackage[T1]{fontenc}
\usepackage{amsmath,amssymb,amsthm}
\usepackage{booktabs}
\usepackage[dvipsnames]{xcolor}
\usepackage[margin=1.15in]{geometry}
\usepackage[colorlinks=true,linkcolor=MidnightBlue,citecolor=OliveGreen,urlcolor=MidnightBlue]{hyperref}

\numberwithin{equation}{section}
\theoremstyle{plain}
\newtheorem{theorem}{Theorem}[section]
\newtheorem{proposition}[theorem]{Proposition}
\newtheorem{lemma}[theorem]{Lemma}
\newtheorem{corollary}[theorem]{Corollary}
\newtheorem*{theoremA}{Theorem A}
\newtheorem*{theoremB}{Theorem B}
\newtheorem*{theoremC}{Theorem C}
\theoremstyle{definition}
\newtheorem{definition}[theorem]{Definition}
\newtheorem{example}[theorem]{Example}

\theoremstyle{remark}
\newtheorem{remark}[theorem]{Remark}

\makeatletter\renewcommand{\p@enumi}{}\makeatother

\newcommand{\Trd}{\operatorname{Trd}}

\newcommand{\Q}{\mathbb{Q}}
\newcommand{\Z}{\mathbb{Z}}
\newcommand{\C}{\mathbb{C}}
\newcommand{\F}{\mathbb{F}}

\newcommand{\Nm}{\operatorname{N}}
\newcommand{\Hh}{\widehat{H}}
\DeclareMathOperator{\Gal}{Gal}
\DeclareMathOperator{\Cl}{Cl}
\DeclareMathOperator{\Res}{Res}
\DeclareMathOperator{\Tr}{Tr}
\DeclareMathOperator{\sgn}{sgn}
\DeclareMathOperator{\Fix}{Fix}
\DeclareMathOperator{\Prd}{Prd}
\DeclareMathOperator{\Nrd}{Nrd}
\DeclareMathOperator{\Br}{Br}
\DeclareMathOperator{\inv}{inv}
\DeclareMathOperator{\ind}{ind}
\DeclareMathOperator{\per}{per}
\DeclareMathOperator{\Sym}{Sym}
\DeclareMathOperator{\End}{End}
\DeclareMathOperator{\GL}{GL}
\DeclareMathOperator{\SL}{SL}
\DeclareMathOperator{\diag}{diag}
\DeclareMathOperator{\coker}{coker}
\DeclareMathOperator{\im}{im}

\newcommand{\leg}[2]{\left(\frac{#1}{#2}\right)}
\newcommand{\Oc}{\mathcal{O}}

\begin{document}

\title[Orbit norms and cyclic cohomology]{Orbit Norms and Cyclic Cohomology:\\
From Circulant Determinants to Reciprocity}

\author{Bill Allombert}
\address{Univ.\ Bordeaux, IMB, UMR 5251, F-33405 Talence, France}
\email{Bill.Allombert@math.u-bordeaux.fr}

\author{Ahmed Sebbar}
\address{Chapman University, One University Drive, Orange, CA 92866, USA \newline
\indent Univ.\ Bordeaux, IMB, UMR 5251, F-33405 Talence, France}
\email{sebbar@chapman.edu, ahmed.sebbar@math.u-bordeaux.fr}


\maketitle

\begin{abstract}

The starting point of this paper is a determinantal relation between a circulant matrix $M$ and its associated $g$-circulant $N$, both built from the coefficients of $f(X)=\sum_{j=0}^{n-1}a_jX^j$. For $n=p$ prime and $g$ a primitive root modulo $p$, \[ \frac{\det(N-I)}{t-1}+\frac{\det M}{t}=1,\qquad t=f(1). \] We show that this relation is a special case of an orbit factorisation theorem for weighted cyclic operators. If $G=\langle\sigma\rangle$ acts on a finite set $S$ and $T(e_s)=u(s)e_{\sigma(s)}$ on the permutation module $K[S]$, with weights $u:S\to K^\times$, then \[ \chi_T(X)=\prod_O\bigl(X^{|O|}-\Nm_O(u)\bigr),\qquad \Nm_O(u)=\prod_{s\in O}u(s), \] the product over the $\sigma$-orbits. For $g$-circulants the permutation is $k\mapsto gk\pmod n$ on Fourier indices, with weights $f(\zeta_n^k)$. When $n=p$ and $g$ is primitive, $\mathbb Z/p\mathbb Z=\{0\}\sqcup(\mathbb Z/p\mathbb Z)^\times$, whence \[ \chi_N(X)=(X-f(1))\bigl(X^{p-1}-\Res(\Phi_p,f)\bigr), \] and evaluation at $X=1$ recovers the motivating identity from the two-orbit decomposition. The orbit-norm formulation also reveals arithmetic structure. The nontrivial block is rationally similar to a semilinear cyclic operator on $\mathbb Q(\zeta_p)$, whose similarity class is governed, via Hilbert's Theorem~90, by the field norm. The sign of multiplication modulo $p$ gives Zolotarev's interpretation of the Legendre symbol, and the Galois action on Gauss sums yields a cyclotomic proof of quadratic reciprocity. In a cyclic algebra over a cyclic extension $L/K$, the same calculation gives the reduced characteristic polynomial $X^n-\Nm_{L/K}(\alpha)a$. Finally, the operators $\sigma-1$ and $N_G=1+\sigma+\cdots+\sigma^{n-1}$ place the calculation in its cohomological setting, leading through Herbrand quotients to the ambiguous class number formula, capitulation, the principal genus, and the norm quotients of class field theory.
\end{abstract}

\normalsize
\pagestyle{plain}
\tableofcontents

\section{Introduction}

The starting point of this work is a determinant identity whose underlying structure is not immediately apparent. Let $p$ be an odd prime, let $g$ be a primitive root modulo $p$, let $M$ be the
$p\times p$ circulant matrix with first row $(a_0,\dots,a_{p-1})$, and let $N$ be the
$g$-circulant matrix with the same first row. If $t=a_0+\dots+a_{p-1}$ is the eigenvalue of
$M$ on the constant vector and $t\neq 0,1$, then
\begin{equation}\label{eq:intro-identity}
\frac{\det(N-I)}{t-1}+\frac{\det M}{t}=1 .
\end{equation}
Nothing in the definition of $N$ suggests that its spectrum should be so tightly bound to
that of $M$: the matrix $N$ is not diagonalised by the Fourier basis, and its eigenvalues
are in general different from those of $M$. The identity becomes transparent once one observes that the Fourier transform turns $N$ into a \emph{weighted cyclic shift}. Multiplication by $g$ permutes the Fourier basis elements, with $(\mathbb Z/p\mathbb Z)^\times$ forming a single orbit of length $p-1$. The product of the weights along this orbit is precisely the cyclotomic norm \[ \Nm_{\Q(\zeta_p)/\Q}\bigl(f(\zeta_p)\bigr)=\frac{\det M}{t}, \qquad f(X)=\displaystyle \sum_{j=0}^{p-1} a_jX^j. \] Consequently, identity \eqref{eq:intro-identity} is not an isolated determinant
computation. It follows from the general orbit characteristic-polynomial theorem applied
to the two multiplication orbits $\{0\}$ and $(\Z/p\Z)^\times$. The theorem gives the explicit characteristic-polynomial formula \[ \chi_N(X) =(X-t)\left(X^{p-1}-\frac{\det M}{t}\right), \] and evaluation at $X=1$ gives \eqref{eq:intro-identity}. The following numerical example makes the deduction concrete. Take $p=5$,
$g=2$, and
\[
f(X)=1+2X+3X^2+4X^3+5X^4.
\]
Then $t=f(1)=15$. For the associated circulant $M=C_f$, Fourier diagonalisation gives
$\det M=1875$, and therefore
\[
\Nm_{\Q(\zeta_5)/\Q}\bigl(f(\zeta_5)\bigr)=\frac{\det M}{t}=125.
\]
The general orbit theorem now yields, without a separate determinant computation,
\[
\chi_N(X)=\det(XI-N)=(X-15)(X^4-125).
\]
Evaluating at $X=1$ gives
\[
\det(I-N)=(1-15)(1-125)=1736.
\]
Since $N$ is a $5\times5$ matrix,
\[
\det(N-I)=(-1)^5\det(I-N)=-1736.
\]
Consequently,
\[
\frac{\det(N-I)}{t-1}+\frac{\det M}{t}
=
\frac{-1736}{14}+\frac{1875}{15}
=
-124+125
=
1.
\]
This deduction is the first instance of the principle that organises the whole paper:
\emph{a cyclic action decomposes into orbits, each orbit carries a multiplicative norm,
and these orbit norms control spectral, cohomological, and arithmetic invariants attached
to the action.}

To make this principle precise, let $K$ be a field, let $S$ be a finite cyclic $G$-set, with $G=\langle\sigma\rangle$, and let \[ u\colon S\longrightarrow K^\times \] be a map assigning to each $s\in S$ a nonzero scalar $u(s)$, called its \emph{weight}. Let \[ K[S]=\bigoplus_{s\in S} K e_s \] be the $K$-vector space with basis $\{e_s:s\in S\}$ indexed by $S$. The associated weighted cyclic operator $T$ is then defined on this basis by \[ T(e_s)=u(s)e_{\sigma s}. \]
Thus, as one traverses an orbit $O$, the successive weights accumulate multiplicatively, giving the \emph{orbit norm} \[ \Nm_O(u)=\prod_{s\in O}u(s). \] The characteristic polynomial of $T$ is completely determined by these orbit norms.

\begin{theoremA}[Orbit characteristic polynomial]
Let
\[
S=\bigsqcup_{i=1}^r O_i
\]
be the orbit decomposition of a finite cyclic $G$-set. Then the weighted cyclic operator
$T=u\sigma$ satisfies
\[
\chi_T(X)
=
\prod_{i=1}^r
\left(X^{|O_i|}-\Nm_{O_i}(u)\right).
\]
\end{theoremA}

Applied to $g$-circulant matrices, Theorem~A shows that the characteristic polynomial factorises according to the orbits of multiplication by $g$ on $\Z/n\Z$. When $p$ is prime and $g$ is a primitive root modulo $p$, there are precisely two orbits, \[ \{0\} \qquad\text{and}\qquad (\Z/p\Z)^\times. \] Consequently, \[ \chi_N(X) = (X-f(1)) \left( X^{p-1} - \Nm_{\Q(\zeta_p)/\Q}\bigl(f(\zeta_p)\bigr) \right). \]
This factorisation is therefore not a separate determinantal phenomenon, but a direct
specialisation of the general orbit theorem. The cyclotomic norm may equivalently be expressed as a resultant:
 \[ \Nm_{\Q(\zeta_p)/\Q}\bigl(f(\zeta_p)\bigr) = \prod_{k=1}^{p-1} f(\zeta_p^k) = \Res(\Phi_p,f). \]
 The same structure admits a deeper interpretation. The block of $N$ corresponding to the orbit $(\Z/p\Z)^\times$ is, as a $\Q$-linear operator, similar to \[ x\longmapsto u\,\sigma(x) \] on the $\Q$-vector space $K=\Q(\zeta_p)$, where \[ u=f(\zeta_p), \qquad \sigma(\zeta_p)=\zeta_p^g. \]
The semilinear formulation brings Hilbert's Theorem~90 into the picture and goes beyond the characteristic-polynomial computation: the similarity class of the block corresponding to $(\Z/p\Z)^\times$ is determined by the associated norm.

\begin{theoremB}[Norm rigidity of semilinear twists] Let $L/K$ be a cyclic extension of degree $n$, with Galois group generated by $\sigma$, and let $u\in L^\times$. Then the $K$-linear operator \[ u\sigma\colon L\longrightarrow L, \qquad x\longmapsto u\,\sigma(x), \] has characteristic polynomial and minimal polynomial \[ X^n-\Nm_{L/K}(u). \] Moreover, if $u'\in L^\times$ satisfies \[ \Nm_{L/K}(u)=\Nm_{L/K}(u'), \] then Hilbert's Theorem~90 provides an element $b\in L^\times$ such that \[ \frac{u'}{u}=\frac{b}{\sigma(b)}. \] Consequently, if $m_b\colon L\to L$ denotes multiplication by $b$, then \[ u'\sigma = m_b\circ(u\sigma)\circ m_b^{-1}. \] Thus, two such semilinear operators are similar as $K$-linear operators whenever their defining elements have the same norm. \end{theoremB}
The permutation underlying a $g$-circulant matrix also carries arithmetic
information. Indeed, its determinant is the sign of the permutation
\[
x\longmapsto gx
\]
of $\Z/p\Z$, which, by Zolotarev's lemma, is equal to the Legendre symbol
\[
\left(\frac{g}{p}\right).
\]
Frobenius and Lerch extended this interpretation to the Jacobi symbol, while
Lehmer obtained an analogue for linear permutations of finite-dimensional
vector spaces over finite fields.

The cyclotomic formulation reveals a related cohomological structure. The
Gauss sum $\tau_p$ explicitly realizes the cocycle associated with the
quadratic character as a coboundary in
\[
H^1\bigl(G,\Q(\zeta_p)^\times\bigr).
\]
Its Galois equivariance, together with the Frobenius congruence, then yields
a proof of quadratic reciprocity.

The orbit norm also admits a noncommutative interpretation through reduced characteristic polynomials in cyclic algebras. Let $L/K$ be a cyclic extension of degree $n$, let $\sigma$ generate $\Gal(L/K)$, and let $a\in K^\times$. The cyclic algebra
\[ A=(L/K,\sigma,a) \]
is the $K$-algebra generated by $L$ and a symbol $\theta$, subject to
\[ \theta^n=a, \qquad \theta x=\sigma(x)\theta \quad (x\in L). \]
As a left $L$-vector space, it decomposes as
\[ A=\bigoplus_{j=0}^{n-1}L\theta^j. \]

We denote by $\Prd_A(y,X)$ the reduced characteristic polynomial of $y\in A$; see, for example, \cite[Chap.~9]{Pierce} or \cite[Chap.~1]{GilleSzamuely}. Thus, if $E/K$ is a splitting field of $A$ and the image of $y$ under an isomorphism
\[ A\otimes_K E\simeq M_n(E) \]
 is $Y\in M_n(E)$, then \[ \Prd_A(y,X)=\det(XI_n-Y). \]
 This polynomial is independent of the splitting field and the chosen isomorphism, and its coefficients lie in $K$. It has the form
 \[ \Prd_A(y,X) = X^n-\Trd_A(y)X^{n-1}+\cdots+(-1)^n\Nrd_A(y), \]
   where $\Trd_A(y)$ and $\Nrd_A(y)$ denote the reduced trace and reduced norm, respectively.
    \begin{theoremC}[Reduced characteristic polynomial] For every $\alpha\in L^\times$, the reduced characteristic polynomial of $\alpha\theta\in A$ is \[ \Prd_A(\alpha\theta,X) = X^n-\Nm_{L/K}(\alpha)\,a. \]
     \end{theoremC}
 When $a=1$, the cyclic algebra is split: \[ (L/K,\sigma,1)\simeq \End_K(L)\simeq M_n(K). \] Under this identification, the reduced characteristic polynomial becomes the ordinary characteristic polynomial, and Theorem~C recovers the characteristic-polynomial formula of Theorem~B. The $g$-circulant identity arises from the cyclotomic specialization \[ L=\Q(\zeta_p), \qquad K=\Q, \] after identifying the relevant block through the Fourier transform.

The second half of the paper turns to the two operators naturally associated
with a cyclic group $G=\langle\sigma\rangle$ of order $m$:
\[
\Delta=\sigma-1,
\qquad
N_G=1+\sigma+\cdots+\sigma^{m-1}.
\]
They satisfy
\[
N_G\Delta=\Delta N_G=0
\]
and define the periodic Tate complex. For permutation modules, the orbit
decomposition and Shapiro's lemma reduce Tate cohomology to the corresponding
stabilizer groups. For arithmetic modules, however, Tate cohomology need not
vanish, and its size is encoded by the Herbrand quotient.

Within this framework, we compare $\det(I-T)$ and the Herbrand quotient as
Euler characteristics arising from two different complexes, without
identifying them: in general, these invariants are not equal. We then trace
the operators $\Delta$ and $N_G$ through the multiplicative group, the ideal
group, and the class group of a cyclic extension $L/K$. Hilbert's
Theorem~90 gives
\[
\ker\!\left(N_G\colon L^\times\to K^\times\right)
=
\operatorname{im}\!\left(\Delta\colon L^\times\to L^\times\right),
\]
where, in multiplicative notation,
\[
\Delta(x)=\frac{\sigma(x)}{x},
\qquad
N_G(x)=\Nm_{L/K}(x).
\]

For the class group $\Cl(L)$, the principal genus theorem identifies the
image of $\Delta$, while capitulation measures the discrepancy between the
group-ring norm and the arithmetic norm. In particular, for a cyclic
unramified extension $L/K$, one obtains
\[
\Hh^{-1}(G,\Cl(L))
\cong
\ker j_{L/K}\cap\operatorname{im}\Nm_{L/K},
\]
where
\[
j_{L/K}\colon\Cl(K)\longrightarrow\Cl(L)
\]
is the extension-of-ideals map. The degree-two theory of cyclic algebras,
together with the Tate--Nakayama isomorphism, then leads to the norm quotients
of class field theory. The final section proposes, as a program rather than
a theorem, an orbit-norm analogue of Iwasawa theory for towers of cyclic
actions.

The orbit norm, the field norm, and the group-ring norm are distinct constructions governed by a common cyclic principle: accumulation over a complete orbit. In the spectral setting, this principle produces the orbit factors governing characteristic polynomials and determinants. For cyclic field extensions, it takes the form of the field norm and leads, through Hilbert's Theorem~90, to the corresponding cohomological vanishing. On cyclic modules, it is encoded by the group-ring norm together with $\sigma-1$; these operators define the two-periodic Tate complex and give rise to Herbrand quotients and their arithmetic applications to ambiguous ideal classes and genera. Thus, the results developed in these different settings are linked by a common cyclic structure, realized in distinct categories and reflected in different invariants.

\subsection*{Organisation}
Sections~\ref{sec:orbits}--\ref{sec:circulants} develop the orbit-norm principle and its
consequences for circulant and $g$-circulant matrices. Section~\ref{sec:semilinear}
interprets these results through gauge transformations, semilinear operators, Hilbert's
Theorem~90 and the skew group algebra. Sections~\ref{sec:signs}--\ref{sec:cyclotomic} treat
the sign of the permutation part, Gauss and Jacobi sums, quadratic reciprocity, Dirichlet
$L$-values at $s=1$, and cyclotomic norms. Section~\ref{sec:algebras} is devoted to cyclic
algebras and their reduced characteristic polynomials. Section~\ref{sec:tate} develops the
Tate complex, Herbrand quotients, and their comparison with determinants.
Section~\ref{sec:arith} passes to units, ideals, class groups, capitulation, and the
principal genus, and Section~\ref{sec:reciprocity} treats reciprocity, towers of cyclic
actions, and concluding remarks.

\subsection*{Standing notation}
For an integer $n\geq 1$ we write $\zeta_n=e^{2\pi i/n}$, and for an odd prime $p$ we put
$\zeta=\zeta_p$ and $K_p=\Q(\zeta_p)$. We identify $\Gal(K_p/\Q)$ with $(\Z/p\Z)^\times$ via
$\sigma_a(\zeta)=\zeta^a$. For a polynomial $f(X)=\sum_{j=0}^{n-1}a_jX^j$ the associated
circulant matrix is $C_f=(a_{j-i})_{i,j\in\Z/n\Z}$. For a finite cyclic group
$G=\langle\sigma\rangle$ and a $G$-module $M$ we write $\Hh^q(G,M)$ for Tate cohomology.
For a finite Galois extension $L/K$ we write $\Nm_{L/K}$ for the field norm, and we
reserve $N_G$ for the group-ring norm $\sum_{\tau\in G}\tau$. The letter $L$ also denotes
Dirichlet $L$-functions $L(s,\psi)$; the two uses never occur in the same formula.

\section{Cyclic actions and orbit decomposition}\label{sec:orbits}

This section fixes the orbit-theoretic framework used throughout. We distinguish an
abstract cyclic group action, the permutation induced by a chosen generator, and the
linearised action on a module. No Fourier analysis, matrix theory, or Galois theory is
needed at this stage.

Let $G=\langle\sigma\rangle$ be a finite cyclic group of order $m$ and let $S$ be a finite
$G$-set, that is, a set equipped with a homomorphism $G\to\Sym(S)$. We write $\sigma s$ for
the image of $s$ under $\sigma$. The action is not assumed faithful, so the permutation
induced by $\sigma$ may have order strictly smaller than $m$.

\begin{definition}
Let $s\in S$. The \emph{orbit} of $s$ is $G\cdot s=\{\sigma^js:0\le j<m\}$ and its
\emph{stabiliser} is $G_s=\{\tau\in G:\tau s=s\}$. The least integer $\ell\geq1$ with
$\sigma^\ell s=s$ is the \emph{orbit length} $\ell(s)$.
\end{definition}

\begin{proposition}\label{prop:orbit-length}
Let $s\in S$ and $\ell=\ell(s)$. Then:
\begin{enumerate}
\item the points $s,\sigma s,\dots,\sigma^{\ell-1}s$ are pairwise distinct;
\item $G\cdot s=\{s,\sigma s,\dots,\sigma^{\ell-1}s\}$;
\item $\ell\mid m$;
\item $G_s=\langle\sigma^\ell\rangle$;
\item $|G\cdot s|=\ell=[G:G_s]$.
\end{enumerate}
\end{proposition}

\begin{proof}
If $\sigma^is=\sigma^js$ with $0\le i<j<\ell$, then $\sigma^{j-i}s=s$ with $0<j-i<\ell$,
contradicting minimality; this is (i). Writing $q=a\ell+r$ with $0\le r<\ell$ gives
$\sigma^qs=\sigma^rs$, which together with (i) proves (ii). Writing $m=a\ell+r$ gives
$s=\sigma^ms=\sigma^rs$, so $r=0$ by minimality; this is (iii). The same division shows
that $\sigma^q$ fixes $s$ exactly when $\ell\mid q$, which is (iv). Finally
$|G_s|=m/\ell$, so $[G:G_s]=\ell=|G\cdot s|$.
\end{proof}

The map $\tau G_s\mapsto\tau s$ identifies the orbit $G\cdot s$ with the homogeneous space
$G/G_s$. Since a finite cyclic group has exactly one subgroup of each order dividing $m$,
a transitive cyclic $G$-set is determined up to isomorphism by its cardinality.

\begin{theorem}[Orbit decomposition]\label{thm:orbit-decomp}
Every finite $G$-set is the disjoint union of its orbits,
$S=\bigsqcup_{i=1}^r G\cdot s_i$, and
\[
|S|=\sum_{i=1}^r\ell(s_i),\qquad \ell(s_i)\mid m .
\]
\end{theorem}

\begin{proof}
The relation $s\sim t\iff t=\tau s$ for some $\tau\in G$ is an equivalence relation whose
classes are the orbits. The divisibility statement is Proposition~\ref{prop:orbit-length}.
\end{proof}

For each divisor $d\mid m$ let $a_d$ be the number of orbits of length $d$. The family
$(a_d)_{d\mid m}$ is the \emph{orbit multiplicity data} of the action, and
$|S|=\sum_{d\mid m}d\,a_d$.

\begin{proposition}\label{prop:Gset-iso}
Two finite $G$-sets are isomorphic if and only if they have the same orbit multiplicity
data.
\end{proposition}

\begin{proof}
An equivariant bijection maps orbits bijectively onto orbits of the same length.
Conversely, if $O=G\cdot s$ and $O'=G\cdot s'$ both have length $\ell$, the map
$\sigma^js\mapsto\sigma^js'$ is well defined and equivariant, because
$\sigma^is=\sigma^js\iff i\equiv j\pmod\ell\iff\sigma^is'=\sigma^js'$. Pairing orbits of
equal length gives the required isomorphism.
\end{proof}

\begin{theorem}[Orbit normal form]\label{thm:normal-form}
Let $S=\bigsqcup_{i=1}^rO_i$ with $\ell_i=|O_i|$, and choose $s_i\in O_i$. Then
$j\mapsto\sigma^js_i$ is a $G$-equivariant bijection $\Z/\ell_i\Z\to O_i$, where $\sigma$
acts on $\Z/\ell_i\Z$ by translation by $1$. Consequently
$S\cong\bigsqcup_{i=1}^r\Z/\ell_i\Z$ with $\sigma(i,j)=(i,j+1)$.
\end{theorem}

\begin{proof}
Well-definedness and injectivity both follow from $\sigma^is_i=\sigma^js_i\iff\ell_i\mid
i-j$, which is Proposition~\ref{prop:orbit-length}. Surjectivity is the definition of
$O_i$, and $\sigma^{j+1}s_i=\sigma(\sigma^js_i)$ gives equivariance.
\end{proof}

The orbit decomposition is canonical, but its identification with a disjoint union of
standard cycles depends on the choice of representatives: replacing $s_i$ by
$\sigma^{c}s_i$ translates the coordinate on $\Z/\ell_i\Z$ by $c$.

The orbit multiplicities can be recovered from fixed-point counts,
which is useful when the action is given through its permutation
operator. For $q\in\mathbb Z$, put
\[
S^{\sigma^q}=\{s\in S:\sigma^q s=s\}.
\]

\begin{proposition}\label{prop:fixed-points}
For every integer $q$,
\[
|S^{\sigma^q}|
=
\sum_{\substack{d\mid m\\ d\mid q}} d\,a_d.
\]
Moreover, for every $q\mid m$,
\[
q\,a_q
=
\sum_{d\mid q}
\mu\!\left(\frac{q}{d}\right)
|S^{\sigma^d}|.
\]
\end{proposition}

\begin{proof}
On an orbit of length $d$, $\sigma^q$ is translation by $q$ on $\Z/d\Z$, which is the
identity if $d\mid q$ and fixed-point free otherwise. Summing over orbits gives the first
formula, and M\"obius inversion of $F(q)=\sum_{d\mid q}B(d)$, with $F(q)=|S^{\sigma^q}|$
and $B(d)=d\,a_d$, gives the second.
\end{proof}

The orbit decomposition linearises immediately.
Let $R$ be a commutative ring and let $R[S]=\bigoplus_{s\in S}Re_s$ be the permutation
module, with $\tau e_s=e_{\tau s}$. For an orbit $O$ put $R[O]=\bigoplus_{s\in O}Re_s$.

\begin{proposition}\label{prop:lin-decomp}
Each $R[O]$ is an $R[G]$-submodule, and $R[S]=\bigoplus_{O\in G\backslash S}R[O]$ as
$R[G]$-modules. Moreover $R[O]\cong R[G/G_s]$ for any $s\in O$.
\end{proposition}

\begin{proof}
The orbits are $G$-stable and partition the basis. The last statement is the
identification $O\cong G/G_s$.
\end{proof}

In the ordered basis
\[
e_s,e_{\sigma s},\dots,e_{\sigma^{\ell-1}s},
\]
the generator acts on $R[O]$ by the cyclic permutation matrix
\[
P_\ell=
\begin{pmatrix}
0&0&\cdots&0&1\\
1&0&\cdots&0&0\\
0&1&\cdots&0&0\\
\vdots&&\ddots&&\vdots\\
0&0&\cdots&1&0
\end{pmatrix}.
\]
Thus, after ordering the basis orbit by orbit, the matrix of $\sigma$
is block diagonal, with blocks
\[
P_{\ell_1},\dots,P_{\ell_r}.
\]

\begin{proposition}\label{prop:perm-charpoly}
Let $K$ be a field. The characteristic polynomial and determinant of
$\sigma$ acting on $K[S]$ are
\[
\chi_\sigma(Y)
=
\prod_{i=1}^r (Y^{\ell_i}-1),
\qquad
\det(\sigma)
=
\prod_{i=1}^r (-1)^{\ell_i-1}
=
(-1)^{|S|-r}.
\]
\end{proposition}

\begin{proof}
It suffices to consider a single orbit $O$ of cardinality $\ell$.
The vector $e_s$ is cyclic for $P_\ell$, since
\[
e_s,\;P_\ell e_s,\;\dots,\;P_\ell^{\ell-1}e_s
\]
is precisely the ordered basis
\[
e_s,e_{\sigma s},\dots,e_{\sigma^{\ell-1}s}.
\]
Hence the minimal polynomial of $P_\ell$ has degree $\ell$.
Since $P_\ell^\ell=I$, this polynomial divides $Y^\ell-1$, and
therefore it is equal to $Y^\ell-1$. As the characteristic polynomial
also has degree $\ell$ and is divisible by the minimal polynomial, we obtain
\[
\chi_{P_\ell}(Y)=Y^\ell-1.
\]
Comparing constant terms gives
\[
\det P_\ell=(-1)^{\ell-1}.
\]
Taking the product over all orbits yields
\[
\chi_\sigma(Y)=\prod_{i=1}^r(Y^{\ell_i}-1)
\]
and
\[
\det(\sigma)
=
\prod_{i=1}^r(-1)^{\ell_i-1}
=
(-1)^{\sum_{i=1}^r(\ell_i-1)}
=
(-1)^{|S|-r}.
\]
\end{proof}

\begin{remark}[Reduction to a single orbit] Every finite cyclic $G$-set decomposes uniquely into a disjoint union of transitive orbits. Consequently, whenever a construction respects this decomposition, its study reduces to the transitive case. Each orbit of cardinality $\ell$ is equivariantly isomorphic to \[ \Z/\ell\Z, \qquad \sigma(j)=j+1. \] The way in which the contributions of the individual orbits combine depends on the construction under consideration. For permutation modules and Tate cohomology the decomposition is a direct sum, whereas characteristic polynomials and determinants are products over the orbits; finite cardinalities are likewise multiplicative when they arise from direct products. Thus it is enough in many of the arguments below to understand a single orbit and then assemble the resulting contributions. The next section introduces weights on such an orbit, leading to the weighted cyclic operators that will be used throughout.
\end{remark}
\section{Weighted cyclic operators and orbit norms}\label{sec:weighted}

Let $K$ be a field, let $S$ be a finite $G$-set with $G=\langle\sigma\rangle$, and let
$u\colon S\to K$ be a function. We regard $u$ as the diagonal operator $e_s\mapsto u(s)e_s$
on $K[S]$.

\begin{definition}
The \emph{weighted cyclic operator} attached to $(S,\sigma,u)$ is $T=u\sigma$ in the sense
\[
T(e_s)=u(s)\,e_{\sigma s}\qquad(s\in S).
\]
For an orbit $O=\{s,\sigma s,\dots,\sigma^{\ell-1}s\}$ the \emph{orbit norm} of $u$ is
\[
\Nm_O(u)=\prod_{j=0}^{\ell-1}u(\sigma^js)=\prod_{x\in O}u(x).
\]
\end{definition}
The orbit norm is independent of the choice of $s\in O$, since replacing $s$ by another element of $O$ merely permutes the factors cyclically. When $u\equiv1$, one recovers the permutation representation.

For each orbit $O\subseteq S$, the subspace $K[O]$ is $T$-stable, since \[ T(e_s)=u(s)e_{\sigma s} \] and $\sigma s\in O$ whenever $s\in O$. Hence the orbit decomposition of $S$ induces the $T$-stable direct-sum decomposition \[ K[S]=\bigoplus_O K[O]. \] It is therefore enough to determine the restriction of $T$ to a single orbit.

Fix an orbit $O=\{s,\sigma s,\dots,\sigma^{\ell-1}s\}$ of length $\ell$. Write $u_j=u(\sigma^js)$ for $0\le j<\ell$. In the basis $e_s,e_{\sigma s},\dots,
e_{\sigma^{\ell-1}s}$ the restriction $T_O$ of $T$ to $K[O]$ is the weighted shift
\[
T_O=\begin{pmatrix}
0&0&\cdots&0&u_{\ell-1}\\
u_0&0&\cdots&0&0\\
0&u_1&\cdots&0&0\\
\vdots&&\ddots&&\vdots\\
0&0&\cdots&u_{\ell-2}&0
\end{pmatrix}.
\]

\begin{lemma}\label{lem:Tell}
$T_O^\ell=\Nm_O(u)\,I$ on $K[O]$.
\end{lemma}

\begin{proof}
For every $x\in O$, $T^\ell e_x=u(x)u(\sigma x)\cdots u(\sigma^{\ell-1}x)e_x=\Nm_O(u)e_x$.
\end{proof}

\begin{theorem}\label{thm:single-orbit}
For an orbit $O$ of length $\ell$, $\chi_{T_O}(X)=X^\ell-\Nm_O(u)$.
\end{theorem}

\begin{proof}
Expand $\det(XI-T_O)$ along the first row. The entry $X$ in position $(1,1)$ contributes
$X\cdot X^{\ell-1}$, since the complementary minor is lower triangular with diagonal $X$.
The entry $-u_{\ell-1}$ in position $(1,\ell)$ contributes
$(-1)^{1+\ell}(-u_{\ell-1})\det(B)$, where $B$ is upper triangular with diagonal entries
$-u_0,\dots,-u_{\ell-2}$. Hence the second contribution is
$(-1)^{1+\ell}(-u_{\ell-1})(-1)^{\ell-1}u_0\cdots u_{\ell-2}=-\Nm_O(u)$.
\end{proof}

\begin{remark}
When all weights are nonzero, $e_s$ is a cyclic vector, so $X^\ell-\Nm_O(u)$ is also the
minimal polynomial of $T_O$. The determinant expansion above holds with no assumption on
the weights.
\end{remark}

Assembling the orbits gives the general formula.

\begin{theorem}[Orbit characteristic polynomial]\label{thm:OCP}
Let
\[
S=\bigsqcup_{i=1}^r O_i,
\qquad
\ell_i=|O_i|,
\qquad
N_i=\Nm_{O_i}(u).
\]
Then
\[
\chi_T(X)
=
\prod_{i=1}^r\bigl(X^{\ell_i}-N_i\bigr).
\]
Consequently,
\[
\det T
=
(-1)^{|S|-r}\prod_{i=1}^r N_i,
\qquad
\det(I-T)
=
\prod_{i=1}^r(1-N_i).
\]
\end{theorem}

\begin{proof}
For each orbit $O_i$, the subspace $K[O_i]$ is $T$-stable, since
\[
T(e_s)=u(s)e_{\sigma s}
\]
and $\sigma s\in O_i$ whenever $s\in O_i$. Hence
\[
K[S]=\bigoplus_{i=1}^r K[O_i]
\]
is a $T$-stable direct-sum decomposition. The characteristic polynomial is therefore
the product of the characteristic polynomials of the restrictions
$T|_{K[O_i]}$. By Theorem~\ref{thm:single-orbit},
\[
\chi_{T|_{K[O_i]}}(X)=X^{\ell_i}-N_i,
\]
and consequently
\[
\chi_T(X)
=
\prod_{i=1}^r\bigl(X^{\ell_i}-N_i\bigr).
\]
Since
\[
\chi_T(0)=(-1)^r\prod_{i=1}^r N_i
\]
and $\det T=(-1)^{|S|}\chi_T(0)$, we obtain
\[
\det T
=
(-1)^{|S|-r}\prod_{i=1}^rN_i.
\]
Finally, evaluating the characteristic polynomial at $X=1$ gives
\[
\det(I-T)=\chi_T(1)
=
\prod_{i=1}^r(1-N_i).
\]
\end{proof}

\section{Circulant and \texorpdfstring{$g$}{g}-circulant matrices}\label{sec:circulants}

We now show that the classical theory of circulant and $g$-circulant matrices
\cite{Davis,AblowBrenner,Brenner63} is a special case of the orbit-norm theory. The
Fourier transform converts a $g$-circulant matrix into a weighted cyclic operator. The
orbits of Section~\ref{sec:orbits} become the orbits of $k\mapsto gk$, and the orbit norms
become products of Fourier eigenvalues.

Let $f(X)=\sum_{j=0}^{n-1}a_jX^j\in\C[X]$. The circulant matrix of $f$ is
\[
C_f=(a_{j-i})_{i,j\in\Z/n\Z}=
\begin{pmatrix}
a_0&a_1&\cdots&a_{n-1}\\
a_{n-1}&a_0&\cdots&a_{n-2}\\
\vdots&\vdots&\ddots&\vdots\\
a_1&a_2&\cdots&a_0
\end{pmatrix}.
\]
Let $P$ be the matrix with $(Px)_i=x_{i+1}$. Then $P^n=I$ and $C_f=f(P)$.

\begin{lemma}\label{lem:commutant}
A matrix $A\in M_n(\C)$ is circulant if and only if $AP=PA$, and
$\{A:AP=PA\}=\C[P]$.
\end{lemma}

\begin{proof}
The relation $AP=PA$ says $A_{i,j-1}=A_{i+1,j}$, that is, each row is the cyclic shift of
the previous one. Since $P$ has $n$ distinct eigenvalues, its commutant is $\C[P]$, which
has dimension $n$ and consists of circulants.
\end{proof}

For $k\in\Z/n\Z$ let $v_k=(\zeta_n^{jk})_{j\in\Z/n\Z}$. Then $Pv_k=\zeta_n^kv_k$, so
\begin{equation}\label{eq:fourier-eig}
C_fv_k=f(\zeta_n^k)\,v_k,\qquad
\det C_f=\prod_{k=0}^{n-1}f(\zeta_n^k).
\end{equation}

We now twist the circulant by the permutation $i\mapsto gi$.
Let $g\in(\Z/n\Z)^\times$, and let $P_g$ be the permutation matrix with
$(P_gx)_i=x_{gi}$, so that $(P_g)_{ij}=\delta_{j,gi}$.

\begin{definition}
The \emph{$g$-circulant matrix} with first row $(a_0,\dots,a_{n-1})$ is
\[
N_g=P_gC_f=(a_{j-gi})_{i,j\in\Z/n\Z}.
\]
\end{definition}

Indeed $(P_gC_f)_{ij}=(C_f)_{gi,j}=a_{j-gi}$, so the $i$-th row is the first row shifted
by $gi$ places. The matrix $C_fP_g$ is conjugate to $P_gC_f$ via $P_g$, so the choice of
convention does not affect characteristic polynomials.

\begin{proposition}\label{prop:gcirc-weighted}
In the Fourier basis,
\[
N_g\,v_k=f(\zeta_n^k)\,v_{gk}\qquad(k\in\Z/n\Z).
\]
Thus $N_g$ is the weighted cyclic operator attached to $S=\Z/n\Z$, $\sigma(k)=gk$ and
$u(k)=f(\zeta_n^k)$.
\end{proposition}

\begin{proof}
$(P_gv_k)_i=\zeta_n^{gik}=(v_{gk})_i$, so $P_gv_k=v_{gk}$, and
$N_gv_k=P_g\bigl(f(\zeta_n^k)v_k\bigr)=f(\zeta_n^k)v_{gk}$.
\end{proof}

\begin{theorem}[Characteristic polynomial of a $g$-circulant]\label{thm:gcirc-general}
Let $\Z/n\Z=\bigsqcup_iO_i$ be the decomposition into orbits of $k\mapsto gk$, and let
$N_i=\prod_{k\in O_i}f(\zeta_n^k)$. Then
\[
\chi_{N_g}(X)=\prod_i\bigl(X^{|O_i|}-N_i\bigr),\qquad
\det(I-N_g)=\prod_i(1-N_i).
\]
\end{theorem}

\begin{proof}
Combine Proposition~\ref{prop:gcirc-weighted} with Theorem~\ref{thm:OCP}. The span of
$\{v_k:k\in O_i\}$ is $N_g$-stable, and the restriction is the weighted cyclic block of
$O_i$.
\end{proof}

\begin{example}
Take $n=8$, $g=3$, and
\[
f(X)=1+X,
\qquad
\zeta=\zeta_8=e^{2\pi i/8}.
\]
Multiplication by $3$ on $\Z/8\Z$ has the orbit decomposition
\[
\Z/8\Z
=
\{0\}\sqcup\{4\}\sqcup\{1,3\}\sqcup\{2,6\}\sqcup\{5,7\}.
\]
The corresponding orbit norms are
\[
N_{\{0\}}=f(1)=2,
\qquad
N_{\{4\}}=f(-1)=0,
\]
and
\[
N_{\{1,3\}}
=(1+\zeta)(1+\zeta^3)
=\sqrt2\,i,
\]
\[
N_{\{2,6\}}
=(1+\zeta^2)(1+\zeta^6)
=2,
\]
while
\[
N_{\{5,7\}}
=(1+\zeta^5)(1+\zeta^7)
=-\sqrt2\,i.
\]
Hence Theorem~\ref{thm:gcirc-general} gives
\[
\chi_{N_3}(X)
=
(X-2)X
(X^2-\sqrt2\,i)
(X^2-2)
(X^2+\sqrt2\,i).
\]
Combining the conjugate quadratic factors,
\[
\chi_{N_3}(X)
=
X(X-2)(X^2-2)(X^4+2).
\]
In particular,
\[
\det(I-N_3)
=
(1-2)(1-0)
(1-\sqrt2\,i)(1-2)(1+\sqrt2\,i)
=3.
\]

This example illustrates the content of
Theorem~\ref{thm:gcirc-general}: the factorisation of the characteristic
polynomial is determined orbit by orbit by the action of multiplication
by $g$ on $\Z/n\Z$. Although the individual orbit factors need not have
rational coefficients, conjugate orbits combine to recover the
characteristic polynomial over the base field.
\end{example}
When $g=1$, every orbit is a singleton, and one recovers \eqref{eq:fourier-eig}; the case $n=1$ is trivial. When $g=-1$, the nontrivial orbits are the pairs $\{k,-k\}$, together with the fixed points satisfying $2k\equiv0\pmod n$. The corresponding quadratic factors are
 \[ X^2-f(\zeta_n^k)f(\zeta_n^{-k}), \]
 and the product
 \[ f(\zeta_n^k)f(\zeta_n^{-k}) \]
 is the relative norm of $f(\zeta_n^k)$ under complex conjugation, whenever $f(\zeta_n^{-k})=\overline{f(\zeta_n^k)}$.

For general $n$ the multiplication orbits of $g$ are more numerous, and
Theorem~\ref{thm:gcirc-general} gives one factor per orbit. The prime case is special
because
\[
\Z/p\Z=\{0\}\sqcup(\Z/p\Z)^\times,
\]
and, for a primitive root, the second set is a single orbit. The trivial Fourier mode
then contributes the factor $X-f(1)$, and all the nontrivial modes together contribute
the single binomial
\[
X^{p-1}-\Res(\Phi_p,f).
\]

\begin{example}
Take
\[
n=9,\qquad g=2,\qquad f(X)=2+X,
\]
and write $\zeta=\zeta_9$. Let $N_{2}$ be the corresponding $9\times9$ $g$-circulant. Multiplication by $2$ on $\Z/9\Z$ has three orbits:
\[
O_0=\{0\},\qquad
O_1=\{3,6\},\qquad
O_2=\{1,2,4,8,7,5\}.
\]
The trivial orbit contributes
\[
W_0=f(1)=3.
\]
For the orbit $\{3,6\}$, since $\zeta^3$ and $\zeta^6$ are the two primitive
cube roots of unity,
\[
W_1
=(2+\zeta^3)(2+\zeta^6)
=\Phi_3(-2)
=3.
\]
For the six-element orbit, which consists of the units modulo $9$,
\[
W_2
=
\prod_{a\in(\Z/9\Z)^\times}(2+\zeta^a)
=
\Phi_9(-2).
\]
Since
\[
\Phi_9(X)=X^6+X^3+1,
\]
we obtain
\[
W_2=\Phi_9(-2)=64-8+1=57.
\]
Theorem~\ref{thm:gcirc-general} therefore gives
\[
\chi_{N_{2}}(X)
=
(X-3)(X^2-3)(X^6-57).
\]
In particular,
\[
\det(I-N_{2})
=
(1-3)(1-3)(1-57)
=
-224.
\]

This example displays exactly what changes for composite modulus: instead of forming a single nontrivial orbit, the nonzero indices split into several orbits under multiplication, and each orbit contributes its own binomial factor to the characteristic polynomial.
\end{example}

\subsection{The primitive-root case}\label{subsec:prim-root}
Let $n=p$ be an odd prime and let $g$ be a primitive root modulo $p$. The orbits of
$k\mapsto gk$ are $\{0\}$ and $(\Z/p\Z)^\times$. Put
\[
t=f(1),\qquad u=f(\zeta)\in K_p,\qquad \sigma=\sigma_g\colon\zeta\mapsto\zeta^g .
\]
Since $\sigma$ generates $\Gal(K_p/\Q)$, the values $f(\zeta^{g^j})=\sigma^j(u)$ are the
Galois conjugates of $u$, and the orbit norm of the nonzero orbit is the field norm
\[
\Nm_{K_p/\Q}(u)=\prod_{a=1}^{p-1}f(\zeta^a)=\Res(\Phi_p,f),
\]
where $\Phi_p(X)=1+X+\dots+X^{p-1}$; the last equality holds because $\Phi_p$ is monic with
roots $\zeta^a$, $1\le a\le p-1$.

\begin{theorem}\label{thm:prim-root}
Let $p$ be an odd prime and let $g$ be a primitive root modulo $p$. Then
\[
\chi_{N_g}(X)
=
(X-t)\bigl(X^{p-1}-\Nm_{K_p/\Q}(u)\bigr)
=
(X-f(1))\bigl(X^{p-1}-\Res(\Phi_p,f)\bigr).
\]
In particular,
\[
\det N_g
=
-t\,\Nm_{K_p/\Q}(u)
=
-\det C_f,
\]
and
\[
\det(N_g-I)
=
(t-1)\bigl(1-\Nm_{K_p/\Q}(u)\bigr).
\]
\end{theorem}

\begin{proof}
This is a direct specialization of the general orbit theory rather
than an independent determinant computation.
Proposition~\ref{prop:gcirc-weighted} identifies $N_g$, in the Fourier
basis, with the weighted cyclic operator on $\Z/p\Z$ associated with
the permutation
\[
k\longmapsto gk
\]
and the weights
\[
k\longmapsto f(\zeta^k).
\]
Since $g$ is a primitive root modulo $p$, this permutation has exactly
two orbits,
\[
\{0\}
\qquad\text{and}\qquad
(\Z/p\Z)^\times.
\]
Theorem~\ref{thm:OCP} therefore gives
\[
\chi_{N_g}(X)
=
(X-f(1))
\left(
X^{p-1}-\prod_{a=1}^{p-1}f(\zeta^a)
\right).
\]
Writing $K_p=\Q(\zeta)$ and $u=f(\zeta)$, we have
\[
\prod_{a=1}^{p-1}f(\zeta^a)
=
\Nm_{K_p/\Q}(u)
=
\Res(\Phi_p,f),
\]
which proves the asserted factorization.

Since $p$ is odd,
\[
\det N_g
=
(-1)^p\chi_{N_g}(0)
=
-t\,\Nm_{K_p/\Q}(u).
\]
On the other hand, \eqref{eq:fourier-eig} gives
\[
\det C_f=t\,\Nm_{K_p/\Q}(u),
\]
and hence
\[
\det N_g=-\det C_f.
\]
Finally,
\[
\det(N_g-I)
=
(-1)^p\chi_{N_g}(1)
=
-(1-t)\bigl(1-\Nm_{K_p/\Q}(u)\bigr),
\]
which is precisely
\[
\det(N_g-I)
=
(t-1)\bigl(1-\Nm_{K_p/\Q}(u)\bigr).
\]
\end{proof}

\begin{corollary}\label{cor:intro-identity}
If $t\neq0,1$, then identity \eqref{eq:intro-identity} holds:
\[
\frac{\det(N_g-I)}{t-1}+\frac{\det C_f}{t}=1 .
\]
\end{corollary}

\begin{proof}
By Theorem~\ref{thm:prim-root} the two terms are $1-\Nm(u)$ and $\Nm(u)$.
\end{proof}

\begin{remark}
The relation $\det N_g=-\det C_f$ for a primitive root $g$ is the special case
$\leg gp=-1$ of Theorem~\ref{thm:det-law} below: $\det N_g=\det(P_g)\det C_f$, and
$\det P_g$ is the Legendre symbol.
\end{remark}

The factorisation of Theorem~\ref{thm:prim-root} reflects an invariant decomposition over $\Q$.
Suppose that the coefficients $a_j$ are rational. Set
\[
E_1=\Q(1,\dots,1),
\qquad
E_2=\left\{x\in\Q^p:\sum_{j=0}^{p-1}x_j=0\right\}.
\]
Every row and every column of $N_g$ has sum $t$. Hence
\[
N_g(1,\dots,1)^{\mathsf T}
=
t(1,\dots,1)^{\mathsf T},
\]
while, for $x\in E_2$,
\[
\sum_i (N_gx)_i
=
t\sum_j x_j
=
0.
\]
Thus
\[
\Q^p=E_1\oplus E_2
\]
is an $N_g$-stable decomposition.

After extending scalars to $K_p=\Q(\zeta_p)$, the space
$E_2\otimes_{\Q}K_p$ is spanned by the nonconstant Fourier basis
vectors $v_1,\dots,v_{p-1}$. Since $g$ is a primitive root modulo
$p$, the nonzero residue classes form the single orbit
\[
1,g,g^2,\dots,g^{p-2}.
\]
Accordingly, in the ordered basis
\[
v_1,v_g,\dots,v_{g^{p-2}},
\]
the restriction of $N_g$ to $E_2\otimes_{\Q}K_p$ is represented by
the weighted cyclic shift with successive weights
\[
u,\sigma(u),\dots,\sigma^{p-2}(u).
\]
Its characteristic polynomial is therefore
\[
\chi_{N_g|_{E_2}}(X)
=
X^{p-1}-\prod_{j=0}^{p-2}\sigma^j(u)
=
X^{p-1}-\Nm_{K_p/\Q}(u).
\]

By contrast, the ordinary circulant $C_f$ preserves the same
decomposition, but acts diagonally on the Fourier basis. Its
restriction to $E_2\otimes_{\Q}K_p$ has eigenvalues
\[
u,\sigma(u),\dots,\sigma^{p-2}(u),
\]
and hence
\[
\chi_{C_f|_{E_2}}(X)
=
\prod_{j=0}^{p-2}\bigl(X-\sigma^j(u)\bigr)
=
\Nm_{K_p(X)/\Q(X)}(X-u).
\]
Thus the ordinary circulant retains the full Galois orbit of $u$ in
its characteristic polynomial, whereas the primitive $g$-circulant
combines that orbit through the single invariant
\[
\Nm_{K_p/\Q}(u).
\]

The example $p=5$, $g=2$, and
\[
f(X)=1+2X+3X^2+4X^3+5X^4,
\]
worked out in the introduction, gives a concrete instance of this
decomposition. In particular, it shows directly how the determinant
identity arises as a specialization of
Theorem~\ref{thm:gcirc-general}.

\section{Semilinear operators, gauge transformations, and Hilbert's Theorem~90}
\label{sec:semilinear}

The factorisation of Section~\ref{sec:weighted} shows that the spectrum of a weighted cyclic operator depends only on its orbit norms. We now ask to what extent these norms determine the operator itself. The answer takes two parallel forms: a combinatorial one for weighted orbits and a field-theoretic one for semilinear operators over a cyclic extension. In both settings, the norm is the complete invariant. Hilbert's Theorem~90 provides the underlying rigidity principle: an element of norm one is a coboundary, and hence gives a trivial twist up to conjugacy.

Let $O=\{s,\sigma s,\dots,\sigma^{\ell-1}s\}$ be a single orbit, $u\colon O\to K^\times$ a
weight, and $T=u\sigma$. For a function $c\colon O\to K^\times$ let $D_c$ be the diagonal
operator $e_x\mapsto c(x)e_x$. We write $\sigma(c)$ for the function $x\mapsto c(\sigma x)$.

\begin{proposition}\label{prop:gauge}
$D_c^{-1}(u\sigma)D_c=u'\sigma$ with $u'=u\cdot c/\sigma(c)$, that is,
$u'(x)=u(x)c(x)/c(\sigma x)$. Moreover $\Nm_O(u')=\Nm_O(u)$.
\end{proposition}

\begin{proof}
$D_c^{-1}(u\sigma)D_ce_x=D_c^{-1}\bigl(u(x)c(x)e_{\sigma x}\bigr)
=u(x)\dfrac{c(x)}{c(\sigma x)}e_{\sigma x}$. In the product
$\prod_{j}c(\sigma^js)/c(\sigma^{j+1}s)$ the factors telescope to $c(s)/c(\sigma^\ell s)=1$.
\end{proof}

Diagonal changes of basis therefore act on weights through the multiplicative
coboundaries $c/\sigma(c)$, and the orbit norm is a conjugacy invariant.

\begin{theorem}[Orbit Hilbert 90]\label{thm:orbitH90}
Let $O$ be a single orbit. The following are equivalent:
\begin{enumerate}
\item $\Nm_O(u)=1$;
\item $u=b/\sigma(b)$ for some function $b\colon O\to K^\times$;
\item $D^{-1}(u\sigma)D=\sigma$ for some diagonal automorphism $D$.
\end{enumerate}
More generally, two weights $u,u'\colon O\to K^\times$ satisfy
\[
\Nm_O(u)=\Nm_O(u')
\]
if and only if the weighted cyclic operators $u\sigma$ and
$u'\sigma$ are conjugate by a diagonal automorphism.
\end{theorem}

\begin{proof}
(ii)$\Rightarrow$(iii): take $D=D_c$ with $c=b^{-1}$. Then
\[
\frac{c}{\sigma(c)}=\frac{\sigma(b)}{b},
\]
so Proposition~\ref{prop:gauge} gives
\[
D^{-1}(u\sigma)D=\sigma.
\]

(iii)$\Rightarrow$(i): the orbit norm is invariant under diagonal
gauge transformations, while the unweighted cyclic operator $\sigma$
has orbit norm $1$.

(i)$\Rightarrow$(ii): choose a base point $s\in O$ and
$b(s)\in K^\times$ arbitrarily. Define recursively
\[
b(\sigma^{j+1}s)
=
u(\sigma^j s)^{-1}b(\sigma^j s).
\]
If $\ell=|O|$, then after one complete circuit of the orbit,
\[
b(\sigma^\ell s)
=
\Nm_O(u)^{-1}b(s)
=
b(s).
\]
Thus $b$ is well defined on $O$, and the defining recursion is
equivalent to
\[
u=\frac{b}{\sigma(b)}.
\]

For the general statement, apply the preceding equivalence to the
quotient $u/u'$ and use Proposition~\ref{prop:gauge}.
\end{proof}

Theorem~\ref{thm:orbitH90} has a natural cohomological interpretation.
On an orbit $O$ of length $\ell$, the generator $\sigma$ acts through the
cyclic group
\[
\overline G=\langle\sigma|_O\rangle\cong\Z/\ell\Z,
\]
and this group acts \emph{freely} and transitively on $O$. The
multiplicative group
\[
\operatorname{Map}(O,K^\times),
\qquad
(\sigma c)(x)=c(\sigma x),
\]
is therefore the coinduced module
$\operatorname{Coind}_{\{1\}}^{\overline G}K^\times$. Since $\overline G$
is cyclic, a $1$-cocycle is determined by its value $u$ on $\sigma$, and
the cocycle condition is precisely
\[
u\,\sigma(u)\cdots\sigma^{\ell-1}(u)=1,
\qquad\text{that is,}\qquad
\Nm_O(u)=1,
\]
while the coboundaries are the functions $b/\sigma(b)$. Shapiro's
lemma~\cite[Chap.~III]{Brown} gives, for $H\le\overline G$ and an
$H$-module $A$,
\[
H^q\bigl(\overline G,\operatorname{Coind}_H^{\overline G}A\bigr)
\cong
H^q(H,A),
\qquad q\geq0,
\]
and with $H=\{1\}$ the right-hand side vanishes for $q\ge1$. Thus
Theorem~\ref{thm:orbitH90} is the explicit form of the vanishing
\[
H^1\bigl(\overline G,\operatorname{Map}(O,K^\times)\bigr)=0:
\]
after the value of $b$ is chosen at one point of the orbit, the recursion
determines it around the whole orbit, and the norm condition guarantees
consistency on returning to the initial point.

Two points should be noted. First, the relevant group is $\overline G$,
not $G$: if $G=\langle\sigma\rangle$ has order $m$ and the stabiliser
$G_s$ is nontrivial, then $\operatorname{Map}(O,K^\times)$ is coinduced
from $G_s$, and
$H^1(G,\operatorname{Map}(O,K^\times))\cong\operatorname{Hom}(G_s,K^\times)$
need not vanish; the $G$-cocycle condition is then only
$\Nm_O(u)^{m/\ell}=1$. Second, no arithmetic property of $K$ is
involved: the argument uses only the cyclic orbit structure and the
group $K^\times$. Arithmetic enters when the weights are elements of a
field on which $\sigma$ acts by automorphisms, which is the semilinear
setting considered next.

\subsection{Semilinear operators on a cyclic extension}
Let $L/K$ be a cyclic Galois extension of degree $n$ with $\Gal(L/K)=\langle\sigma\rangle$.
For $\alpha\in L$, the map
\[
f_\alpha\colon L\to L,\qquad f_\alpha(x)=\alpha\,\sigma(x),
\]
is $K$-linear and $\sigma$-semilinear: $f_\alpha(\lambda x)=\sigma(\lambda)f_\alpha(x)$ for
$\lambda\in L$. It is $L$-linear only if $\sigma=\mathrm{id}$. For $1\le i\le n$ put
$\Nm_i(\alpha)=\alpha\sigma(\alpha)\cdots\sigma^{i-1}(\alpha)$, so that $\Nm_n=\Nm_{L/K}$.

\begin{theorem}\label{thm:semilinear-cyclic}
For $\alpha\in L^\times$, the characteristic and minimal polynomial of $f_\alpha$ over $K$
are both $X^n-\Nm_{L/K}(\alpha)$. In particular
$\det(\mathrm{id}-f_\alpha)=1-\Nm_{L/K}(\alpha)$.
\end{theorem}

\begin{proof}
By induction, $f_\alpha^i(x)=\Nm_i(\alpha)\sigma^i(x)$, and therefore
$f_\alpha^n=\Nm_{L/K}(\alpha)\,\mathrm{id}$. Suppose $\sum_{i=0}^{m}c_if_\alpha^i=0$ with
$c_i\in K$ and $m<n$. Then $\sum_ic_i\Nm_i(\alpha)\sigma^i=0$ as maps $L\to L$. By
Dedekind's theorem the automorphisms $\sigma^0,\dots,\sigma^{n-1}$ are linearly independent
over $L$ \cite[Ch.~VI, Thm.~4.1]{LangAlgebra}, so $c_i\Nm_i(\alpha)=0$ and hence $c_i=0$
for all $i$. The minimal polynomial therefore has degree at least $n=\dim_KL$. Since
$X^n-\Nm_{L/K}(\alpha)$ annihilates $f_\alpha$, it is the minimal polynomial, and, having
degree $\dim_KL$, it is also the characteristic polynomial.
\end{proof}

\begin{corollary}[Hilbert's Theorem~90]\label{cor:H90}
If $\Nm_{L/K}(\alpha)=1$, there exists $\beta\in L^\times$ with $\alpha=\beta/\sigma(\beta)$.
Equivalently $H^1(\Gal(L/K),L^\times)=1$ \cite{SerreGC,SerreLocal}.
\end{corollary}

\begin{proof}
By Theorem~\ref{thm:semilinear-cyclic}, $\det(\mathrm{id}-f_\alpha)=0$. So there is
$x\neq0$ with $\alpha\sigma(x)=x$, and we take $\beta=x$.
\end{proof}

\begin{theorem}[Norm rigidity]\label{thm:rigidity}
Let $\alpha,\alpha'\in L^\times$. The operators $f_\alpha$ and $f_{\alpha'}$ are conjugate
by multiplication by an element of $L^\times$ if and only if
$\Nm_{L/K}(\alpha)=\Nm_{L/K}(\alpha')$. In particular they are then similar as $K$-linear
operators.
\end{theorem}

\begin{proof}
For $c\in L^\times$ let $m_c$ denote multiplication by $c$. Then
$m_c^{-1}f_\alpha m_c(x)=c^{-1}\alpha\sigma(c)\sigma(x)$, so $m_c^{-1}f_\alpha m_c=f_{\alpha'}$
if and only if $\alpha/\alpha'=c/\sigma(c)$. By Corollary~\ref{cor:H90}, such a $c$ exists
precisely when $\Nm_{L/K}(\alpha/\alpha')=1$.
\end{proof}

The rigidity theorem compares two elements of $L$. It is often useful to compare $f_u$
with a \emph{scalar} twist $\alpha\sigma$, where $\alpha$ is an $n$-th root of
$\Nm_{L/K}(u)$. Such a root does not usually lie in $L$, so some care is needed.

\begin{proposition}\label{prop:scalar-twist}
Let $L/K$ be a cyclic extension of degree $n$ with
\[
\Gal(L/K)=\langle\sigma\rangle,
\]
and let $u\in L^\times$. Choose $\alpha$ in an algebraic closure of
$K$ such that
\[
\alpha^n=\Nm_{L/K}(u),
\]
and put
\[
F=K(\alpha),
\qquad
L'=LF.
\]
Assume that $L\cap F=K$. Then $\sigma$ extends uniquely to an
$F$-automorphism of $L'$, again denoted by $\sigma$, and
\[
\Gal(L'/F)=\langle\sigma\rangle.
\]
Moreover, there exists $b\in L'^\times$ such that
\[
m_b^{-1}(u\sigma)m_b=\alpha\sigma
\qquad\text{on }L'.
\]
Consequently,
\[
\chi_{u\sigma}(X)
=
X^n-\Nm_{L/K}(u).
\]
Over an algebraic closure of $F$, the eigenvalues of $u\sigma$ are
\[
\alpha\varepsilon^r,
\qquad
0\le r<n,
\]
where $\varepsilon$ is a primitive $n$-th root of unity.
\end{proposition}

\begin{proof}
Since $L/K$ is Galois and $L\cap F=K$, the extensions $L$ and $F$
are linearly disjoint over $K$. Hence restriction induces an
isomorphism
\[
\Gal(L'/F)\cong\Gal(L/K),
\]
so $\sigma$ extends uniquely to an $F$-automorphism of $L'$ and
generates $\Gal(L'/F)$. Moreover, for $u\in L^\times$,
\[
\Nm_{L'/F}(u)=\Nm_{L/K}(u).
\]
Since $\alpha\in F$, we therefore have
\[
\Nm_{L'/F}\left(\frac{u}{\alpha}\right)
=
\frac{\Nm_{L'/F}(u)}{\alpha^n}
=
\frac{\Nm_{L/K}(u)}{\alpha^n}
=
1.
\]
Hilbert's Theorem~90 gives $b\in L'^\times$ such that
\[
\frac{u}{\alpha}
=
\frac{b}{\sigma(b)}.
\]
Equivalently,
\[
m_b^{-1}(u\sigma)m_b=\alpha\sigma,
\]
by the same computation as in the proof of
Theorem~\ref{thm:rigidity}.

By the normal basis theorem, there exists $\theta\in L'$ such that
\[
\theta,\sigma(\theta),\dots,\sigma^{n-1}(\theta)
\]
is an $F$-basis of $L'$. With respect to this basis, $\sigma$ acts
by cyclic permutation:
\[
\theta\longmapsto\sigma(\theta)\longmapsto\cdots
\longmapsto\sigma^{n-1}(\theta)\longmapsto\theta.
\]
Hence
\[
\chi_\sigma(X)=X^n-1.
\]
Multiplication by the scalar $\alpha\in F$ gives
\[
\chi_{\alpha\sigma}(X)
=
X^n-\alpha^n
=
X^n-\Nm_{L/K}(u).
\]
Since $L$ and $F$ are linearly disjoint over $K$, one has
$L'=L\otimes_KF$, and $u\sigma$ on $L'$ is the $F$-linear extension of
$u\sigma$ on $L$; in particular both have the same characteristic
polynomial. Since $u\sigma$ and $\alpha\sigma$ are conjugate over $F$,
it follows that
\[
\chi_{u\sigma}(X)
=
X^n-\Nm_{L/K}(u).
\]

Finally, after extending scalars to an algebraic closure of $F$, let
$\varepsilon$ be a primitive $n$-th root of unity. The roots of
$X^n-1$ are
\[
1,\varepsilon,\dots,\varepsilon^{n-1},
\]
so the eigenvalues of $\sigma$ are $\varepsilon^r$, $0\le r<n$.
Consequently, the eigenvalues of $\alpha\sigma$, and hence of
$u\sigma$, are
\[
\alpha\varepsilon^r,
\qquad
0\le r<n.
\]
\end{proof}

\subsection{The \texorpdfstring{$g$}{g}-circulant block as the operator
\texorpdfstring{$u\sigma$}{u sigma}}
\label{subsec:gcirc-semilinear}

We return to the setting of Theorem~\ref{thm:prim-root}. Thus $p$ is
an odd prime, $g$ is a primitive root modulo $p$, and
\[
\zeta=\zeta_p=e^{2\pi i/p},
\qquad
K_p=\Q(\zeta),
\qquad
\sigma=\sigma_g\in\Gal(K_p/\Q),
\qquad
\sigma(\zeta)=\zeta^g.
\]
Since $g$ is a primitive root modulo $p$, the automorphism $\sigma$
generates the cyclic Galois group
\[
\Gal(K_p/\Q)=\langle\sigma\rangle,
\qquad
[K_p:\Q]=p-1.
\]

Let
\[
N_g=C_g(a_0,\dots,a_{p-1})
\]
be the $g$-circulant matrix considered above, where the coefficients
$a_j$ are rational, and let
\[
f(X)=\sum_{j=0}^{p-1}a_jX^j.
\]
We set
\[
u=f(\zeta)\in K_p.
\]
Then
\[
\sigma^r(u)
=
f\bigl(\zeta^{g^r}\bigr),
\qquad
0\le r\le p-2,
\]
and therefore
\[
\Nm_{K_p/\Q}(u)
=
\prod_{r=0}^{p-2}\sigma^r(u)
=
\prod_{k=1}^{p-1}f(\zeta^k).
\]

We now identify the nontrivial rational block of $N_g$ with the
$\Q$-linear operator $u\sigma$ on $K_p$. The rational permutation
module $\Q^p$ decomposes as
\[
\Q^p=E_1\oplus E_2,
\]
where
\[
E_1=\Q(1,\dots,1)
\]
and
\[
E_2
=
\left\{
x=(x_0,\dots,x_{p-1})\in\Q^p:
\sum_{j=0}^{p-1}x_j=0
\right\}.
\]
The subspace $E_2$ has dimension $p-1$ and is invariant under $N_g$.

After extending scalars to $K_p$, introduce the Fourier vectors
\[
v_k
=
(1,\zeta^k,\zeta^{2k},\dots,\zeta^{(p-1)k})^T,
\qquad
k\in\Z/p\Z.
\]
The vector $v_0$ spans the scalar extension of $E_1$, while
\[
E_2\otimes_{\Q}K_p
=
\bigoplus_{k=1}^{p-1}K_pv_k.
\]
Since multiplication by $g$ acts transitively on
$(\Z/p\Z)^\times$, the vectors
\[
v_1,v_g,v_{g^2},\dots,v_{g^{p-2}}
\]
form an ordered basis of $E_2\otimes_{\Q}K_p$.

With respect to this basis, the scalar extension of $N_g|_{E_2}$ is
a weighted cyclic shift with successive weights
\[
u,\sigma(u),\dots,\sigma^{p-2}(u).
\]
The product of the weights around the unique nontrivial orbit is
therefore
\[
u\,\sigma(u)\cdots\sigma^{p-2}(u)
=
\Nm_{K_p/\Q}(u).
\]
Accordingly, Theorem~\ref{thm:gcirc-general} gives
\[
\chi_{N_g|_{E_2}}(X)
=
X^{p-1}-\Nm_{K_p/\Q}(u).
\]

This weighted cyclic description admits a rational interpretation in
terms of the Galois action on $K_p$. The nontrivial block of $N_g$
is not merely governed by the same norm as the semilinear twist
$u\sigma$: the two operators are similar over $\Q$.

\begin{theorem}\label{thm:gcirc-semilinear}
Assume that $u\neq0$. The restriction of $N_g$ to
\[
E_2
=
\left\{
x\in\Q^p:\sum_{j=0}^{p-1}x_j=0
\right\}
\]
is similar over $\Q$ to the $\Q$-linear operator
\[
f_u=u\sigma
\]
on $K_p$. Moreover,
\[
\mu_{N_g|_{E_2}}(X)
=
\chi_{N_g|_{E_2}}(X)
=
\mu_{f_u}(X)
=
\chi_{f_u}(X)
=
X^{p-1}-\Nm_{K_p/\Q}(u).
\]
\end{theorem}

\begin{proof}
By Theorem~\ref{thm:semilinear-cyclic}, the $\Q$-linear operator
\[
f_u=u\sigma
\]
on $K_p$ is cyclic, with
\[
\mu_{f_u}(X)
=
\chi_{f_u}(X)
=
X^{p-1}-\Nm_{K_p/\Q}(u).
\]

We now consider $N_g|_{E_2}$. After extending scalars from $\Q$ to
$K_p$, the space
\[
E_2\otimes_{\Q}K_p
\]
has the ordered basis
\[
v_1,v_g,\dots,v_{g^{p-2}},
\]
with respect to which the scalar extension of $N_g|_{E_2}$ is a
weighted cyclic shift with successive weights
\[
u,\sigma(u),\dots,\sigma^{p-2}(u).
\]

Since $u\neq0$, all its Galois conjugates
\[
u,\sigma(u),\dots,\sigma^{p-2}(u)
\]
are nonzero. Hence $v_1$ is a cyclic vector: its successive images
under the scalar extension of $N_g|_{E_2}$ are nonzero scalar
multiples of
\[
v_g,v_{g^2},\dots,v_{g^{p-2}},v_1,
\]
and therefore span $E_2\otimes_{\Q}K_p$. Thus the scalar extension of
$N_g|_{E_2}$ is cyclic and has minimal polynomial of degree $p-1$.

Since the minimal polynomial is unchanged under extension of scalars,
it follows that
\[
\deg\mu_{N_g|_{E_2}}=p-1.
\]
As
\[
\dim_{\Q}E_2=p-1,
\]
the minimal polynomial of $N_g|_{E_2}$ coincides with its
characteristic polynomial. By Theorem~\ref{thm:gcirc-general},
\[
\chi_{N_g|_{E_2}}(X)
=
X^{p-1}-\Nm_{K_p/\Q}(u),
\]
and hence
\[
\mu_{N_g|_{E_2}}(X)
=
\chi_{N_g|_{E_2}}(X)
=
X^{p-1}-\Nm_{K_p/\Q}(u).
\]

Thus $N_g|_{E_2}$ and $f_u=u\sigma$ are cyclic $\Q$-linear
operators of dimension $p-1$ with the same characteristic
polynomial. Each is therefore similar over $\Q$ to the companion
matrix of
\[
X^{p-1}-\Nm_{K_p/\Q}(u).
\]
Consequently,
\[
N_g|_{E_2}\sim_{\Q}u\sigma.
\]
\end{proof}

\begin{remark}
Theorem~\ref{thm:gcirc-semilinear} identifies the nontrivial rational
block of the $g$-circulant matrix with a semilinear Galois twist.
The appearance of
\[
\Nm_{K_p/\Q}(u)
\]
in the characteristic polynomial is therefore intrinsic. Indeed,
since $\sigma^{p-1}=1$,
\[
(u\sigma)^{p-1}
=
u\,\sigma(u)\cdots\sigma^{p-2}(u)
=
\Nm_{K_p/\Q}(u)\,\mathrm{id}_{K_p}.
\]
Thus the weighted cyclic description over $K_p$ and the semilinear
description over $\Q$ are two realizations of the same cyclic
structure.
\end{remark}

\begin{remark}
The similarity also has a transparent description after extending
scalars to $\C$. Under the canonical decomposition
\[
K_p\otimes_{\Q}\C
\cong
\prod_{a\in(\Z/p\Z)^\times}\C,
\qquad
x\otimes1
\longmapsto
\bigl(\sigma_a(x)\bigr)_a,
\]
multiplication by $u$ becomes the diagonal operator
\[
\diag\bigl(\sigma_a(u)\bigr)_
{a\in(\Z/p\Z)^\times},
\]
whereas $\sigma=\sigma_g$ permutes the components cyclically according
to multiplication by $g$. Hence the scalar extension of $u\sigma$
is a weighted cyclic shift whose weights are precisely
\[
\sigma_a(u)=f(\zeta^a),
\qquad
a\in(\Z/p\Z)^\times.
\]
These are exactly the weights occurring in the scalar extension of
$N_g|_{E_2}$. Thus, over $\C$, the relationship between the
$g$-circulant block and the operator $u\sigma$ is visible directly
at the level of their weighted cyclic realizations.
\end{remark}

We can give a skew-group interpretation. The preceding semilinear
calculus may be formulated in the skew group algebra
\[
L[G]=\bigoplus_{\tau\in G}L\tau,
\]
whose multiplication is determined by
\[
\tau\lambda=\tau(\lambda)\tau,
\qquad
\tau\in G,\quad \lambda\in L.
\]
The element $u\sigma\in L[G]$ acts on $L$ as the $K$-linear operator
$f_u=u\sigma$, and the identities
\[
(u\sigma)^r
=
u\,\sigma(u)\cdots\sigma^{r-1}(u)\,\sigma^r
\]
and
\[
(u\sigma)^n=\Nm_{L/K}(u)
\]
hold in $L[G]$. Thus the appearance of the norm is a consequence of
the skew relation
\[
\sigma u=\sigma(u)\sigma,
\]
rather than of ordinary commutative polynomial calculus.

The natural action gives an isomorphism
\[
L[G]\simeq\End_K(L)\simeq M_n(K),
\]
by Dedekind independence and a dimension count. Hence $L[G]$ is the
split crossed product, or equivalently the split cyclic algebra
\[
(L/K,\sigma,1).
\]
Replacing the relation $\sigma^n=1$ by
\[
\sigma^n=a,
\qquad
a\in K^\times,
\]
leads to the cyclic algebras considered in
Section~\ref{sec:algebras}. In this sense, Theorem~C of the
Introduction is the non-split counterpart of
Theorem~\ref{thm:semilinear-cyclic}.

\section{The permutation part: Zolotarev, Frobenius--Lerch, and Lehmer}
\label{sec:signs}

Since
\[
N_g=P_gC_f,
\]
the determinant of a $g$-circulant differs from that of the
corresponding circulant by the sign of the permutation
\[
x\longmapsto gx.
\]
For prime modulus this sign is a quadratic character, which is the
matrix form of Zolotarev's lemma~\cite{Zolotarev}. We begin with a
simple character-theoretic description of the underlying cyclic
action.

Let $p$ be an odd prime,
\[
U_p=(\Z/p\Z)^\times,
\]
let $g$ be a generator of $U_p$, and let
\[
T(x)=gx.
\]
Then $T$ is a single cycle of length $p-1$, and
$|\Fix(T^n)|$ equals $p-1$ if $(p-1)\mid n$ and $0$ otherwise.

\begin{proposition}\label{prop:fix-char}
For every $n\geq1$,
\[
|\Fix(T^n)|
=
\sum_{\chi}\chi(g^n),
\]
where the sum runs over the characters of
$(\Z/p\Z)^\times$.
\end{proposition}

\begin{proof}
The pull-back operator
\[
T^*\phi(x)=\phi(gx)
\]
permutes the delta functions on $U_p$, and hence
\[
\Tr(T^{*n})=|\Fix(T^n)|.
\]
On the other hand, in the character basis one has
\[
T^*\chi=\chi(g)\chi,
\]
and therefore
\[
\Tr(T^{*n})
=
\sum_{\chi}\chi(g)^n
=
\sum_{\chi}\chi(g^n).
\]
\end{proof}

This may be viewed as the zero-dimensional case of the Lefschetz
fixed-point formula: for a finite set only
\[
H^0(U_p;\C)\cong\C^{U_p}
\]
contributes. Weintraub~\cite{Weintraub} explains how the
Atiyah--Bott formula~\cite{AtiyahBott} for
$PSL_2(\Z/p\Z)$ recovers quadratic reciprocity; the preceding
calculation is a finite shadow of that mechanism.

We now return to the determinant. The sign of the permutation part
is precisely the quadratic character appearing in Zolotarev's
lemma.

\begin{theorem}[Zolotarev \cite{Zolotarev}]
\label{thm:det-law}
Let $p$ be an odd prime and let
$g\in(\Z/p\Z)^\times$. Then
\[
\det P_g
=
\sgn(x\mapsto gx)
=
\leg gp.
\]
Consequently, for every $f$,
\[
\det N_g
=
\leg gp\,\det C_f.
\]
\end{theorem}

\begin{proof}
The point $0$ is fixed, so it suffices to compute the sign of
multiplication by $g$ on the cyclic group
$(\Z/p\Z)^\times$, whose order $p-1$ is even.

Let $d$ be the order of $g$. The permutation $x\mapsto gx$ on
$(\Z/p\Z)^\times$ consists of $(p-1)/d$ cycles, each of length $d$.
Its sign is therefore
\[
(-1)^{(d-1)(p-1)/d}.
\]
This sign is $-1$ precisely when $d$ is even and $(p-1)/d$ is odd,
or equivalently when the $2$-part of $d$ is the full $2$-part of
$p-1$. In a cyclic group of even order, this is exactly the
condition that $g$ is not a square. Hence
\[
\sgn(x\mapsto gx)=\leg gp.
\]
The determinant identity follows immediately from
\[
N_g=P_gC_f.
\]
\end{proof}

In the Fourier basis, $P_g$ permutes the Fourier lines by
\[
k\longmapsto gk,
\]
so the same sign appears as the sign of the induced permutation of
the Fourier indices. The eigenvalue multisets of $N_g$ and $C_f$
are in general different, however, and therefore
Theorem~\ref{thm:det-law} cannot be obtained merely by comparing
their spectra.

The preceding argument also gives a useful finite-field formulation.
For any cyclic group $A$ of even order and any $a\in A$, the sign of
the multiplication
\[
x\longmapsto ax
\]
is $-1$ precisely when $a\notin A^2$. Applied to
$A=\F_q^\times$, with $q$ odd, this shows that the sign of
multiplication by $a$ on $\F_q$ is the quadratic character
\[
\chi_q(a)
=
a^{(q-1)/2}\in\{\pm1\}.
\]

The prime-modulus formula extends naturally to arbitrary odd moduli,
with the Legendre symbol replaced by the Jacobi symbol.

\begin{theorem}[Frobenius, Lerch, Brenner]
\label{thm:Jacobi-sign}
Let $n$ be odd and let $g\in(\Z/n\Z)^\times$. Then the sign of the
permutation
\[
x\longmapsto gx
\]
of $\Z/n\Z$ is the Jacobi symbol
\[
\sgn(x\mapsto gx)=\leg gn.
\]
Consequently, for the $n\times n$ $g$-circulant,
\[
\det N_g
=
\leg gn\,\det C_f.
\]
\end{theorem}

For a proof, reducing the assertion by the Chinese remainder theorem
to prime powers, see
\cite{Lerch,Brenner62,Riesz}; for further discussion see
\cite{Brenner73,Tzermias}.

\begin{example}
For $n=15$ and $g=2$, multiplication by $2$ on $\Z/15\Z$ has cycle
decomposition
\[
(0)(1\,2\,4\,8)(3\,6\,12\,9)(5\,10)(7\,14\,13\,11).
\]
There are four cycles of even length, and hence the sign is
\[
+1
=
\leg{2}{15}
=
\leg23\leg25.
\]

For $n=21$ and $g=2$, the cycle decomposition is
\[
(0)(1\,2\,4\,8\,16\,11)
(3\,6\,12)
(5\,10\,20\,19\,17\,13)
(7\,14)
(9\,18\,15).
\]
There are three cycles of even length, so
\[
\sgn(x\mapsto2x)
=
-1
=
\leg{2}{21}
=
\leg23\leg27.
\]
Notice that the restriction to the units,
\[
(1\,2\,4\,8\,16\,11)
(5\,10\,20\,19\,17\,13),
\]
has sign $+1$. Thus, for composite modulus, the cycles through the
non-units are essential.
\end{example}

There is also a higher-dimensional finite-field analogue. Here the
quadratic character of the scalar multiplier is replaced by the
quadratic character of the determinant.

\begin{theorem}[Lehmer \cite{Lehmer}]
\label{thm:Lehmer}
Let $q$ be an odd prime power and let
$A\in\GL_n(\F_q)$. Then the sign of the permutation
\[
x\longmapsto Ax
\]
of $\F_q^n$ is
\[
\sgn(x\mapsto Ax)=\chi_q(\det A).
\]
\end{theorem}

\begin{proof}
The map
\[
A\longmapsto\sgn(x\mapsto Ax)
\]
is a homomorphism
\[
\GL_n(\F_q)\longrightarrow\{\pm1\}.
\]
For odd $q$, the group $\SL_n(\F_q)$ is the commutator subgroup of
$\GL_n(\F_q)$, so this homomorphism is trivial on it and factors through
the determinant. Thus it has the form
\[
\psi\circ\det
\]
for a character
\[
\psi:\F_q^\times\longrightarrow\{\pm1\}.
\]

Take
\[
A=\diag(a,1,\dots,1).
\]
The induced permutation of $\F_q^n$ is a disjoint union of
$q^{n-1}$ copies of the permutation
\[
x_1\longmapsto ax_1
\]
of $\F_q$. Each copy has sign $\chi_q(a)$ by the preceding
finite-field form of Zolotarev's argument. Since $q$ is odd,
$q^{n-1}$ is odd, and therefore
\[
\psi(a)=\chi_q(a).
\]
It follows that
\[
\sgn(x\mapsto Ax)=\chi_q(\det A).
\]
\end{proof}

\begin{remark}
The formula
\[
\sgn=(\det A)^{(q^n-1)/(q-1)},
\]
which appears in some sources, is not correct as an identity in
$\{\pm1\}\subset\Z$. The quadratic character is instead
\[
\chi_q(\det A)
=
(\det A)^{(q-1)/2}.
\]
\end{remark}

The results above show that the permutation contribution to a
$g$-circulant determinant belongs to a broader principle: the sign
of a natural permutation arising from multiplication or a linear
action is detected by a quadratic character. There is another way
to encode the same permutation data, now through the numbers of
periodic points of its iterates. This leads naturally to a dynamical
zeta function.

\subsection{The Artin--Mazur zeta function}

For a permutation $f$ of a finite set $Y$, its Artin--Mazur zeta
function is
\[
\zeta_f(t)
=
\exp\left(
\sum_{n\geq1}
|\Fix(f^n)|\,\frac{t^n}{n}
\right).
\]
The cycle decomposition of $f$ gives a complete description of this
function.

\begin{proposition}\label{prop:AM}
Suppose that $f$ has $m_\ell$ cycles of length $\ell$, and let
$P_f$ be its permutation matrix. Then
\[
\zeta_f(t)
=
\frac{1}{\det(I-tP_f)}
=
\prod_{\ell\geq1}(1-t^\ell)^{-m_\ell}.
\]
If $|Y|=\nu$ and $f$ has $r$ cycles, then $\det(I-tP_f)$ has degree
$\nu$, constant term $1$, and leading coefficient
\[
(-1)^r=(-1)^\nu\sgn(f).
\]
\end{proposition}

\begin{proof}
The cycle decomposition gives
\[
|\Fix(f^n)|
=
\sum_{\ell\mid n}\ell m_\ell.
\]
Consequently,
\[
\begin{aligned}
\sum_{n\geq1}
|\Fix(f^n)|\,\frac{t^n}{n}
&=
\sum_{\ell\geq1}
m_\ell
\sum_{k\geq1}\frac{t^{k\ell}}{k} \\
&=
-\sum_{\ell\geq1}
m_\ell\log(1-t^\ell),
\end{aligned}
\]
and exponentiation yields
\[
\zeta_f(t)
=
\prod_{\ell\geq1}(1-t^\ell)^{-m_\ell}.
\]

On the other hand, each cycle of length $\ell$ contributes the
$\ell$-th roots of unity as eigenvalues of $P_f$, and hence
\[
\det(I-tP_f)
=
\prod_{\ell\geq1}(1-t^\ell)^{m_\ell}.
\]
This proves the determinant formula.

If the cycle lengths are $\ell_1,\dots,\ell_r$, then
\[
\nu=\ell_1+\cdots+\ell_r
\]
and
\[
\det(I-tP_f)
=
\prod_{j=1}^r(1-t^{\ell_j}).
\]
Its leading term is therefore
\[
(-1)^rt^\nu.
\]
Finally,
\[
\sgn(f)
=
\prod_{j=1}^r(-1)^{\ell_j-1}
=
(-1)^{\nu-r},
\]
so
\[
(-1)^r=(-1)^\nu\sgn(f).
\]
\end{proof}

There is no limit as $t\to1^-$ that directly recovers $\sgn(f)$,
since
\[
\det(I-tP_f)
\]
vanishes to order $r$ at $t=1$. The sign is encoded instead in its
signed leading coefficient.

\begin{corollary}\label{cor:leading}
Let $n$ be odd and
$g\in(\Z/n\Z)^\times$. If $P_g$ acts on
$\C^{\Z/n\Z}$ by the permutation $x\mapsto gx$, then the leading
coefficient of
\[
\det(I-tP_g)
\]
is
\[
-\leg gn.
\]
\end{corollary}

\begin{proof}
By Proposition~\ref{prop:AM}, the leading coefficient is
\[
(-1)^n\sgn(x\mapsto gx).
\]
Since $n$ is odd, Theorem~\ref{thm:Jacobi-sign} gives
\[
(-1)^n\sgn(x\mapsto gx)
=
-\leg gn.
\]
\end{proof}

\begin{remark}
The formal product
\[
\prod_{p\ {\rm odd}}
(1-t^{p-1})^{-1}
\]
collects the zeta functions of the single-orbit actions
$x\mapsto gx$ on $(\Z/p\Z)^\times$, where $g$ is a primitive root
modulo $p$. Its logarithmic derivative, multiplied by $t$,
\[
\sum_{p\ {\rm odd}}\sum_{k\geq1}
(p-1)t^{k(p-1)},
\]
has a form reminiscent of the von Mangoldt series, with $p-1$ in
place of $\log p$. There is likewise a formal resemblance to the
product structure of an Ihara zeta function. These are structural
analogies only, and no analytic conclusion is intended.
\end{remark}

\section{Gauss sums, Jacobi sums, and quadratic reciprocity}
\label{sec:gauss}

Throughout this section $p$ is an odd prime,
\[
\zeta=\zeta_p=e^{2\pi i/p},
\qquad
K_p=\Q(\zeta),
\qquad
G=\Gal(K_p/\Q),
\]
with
\[
\sigma_a(\zeta)=\zeta^a.
\]
We write
\[
\chi_p(a)=\leg ap.
\]
For a multiplicative character $\chi$ of $\F_p^\times$, extended by
$\chi(0)=0$, its Gauss sum is
\[
\tau(\chi)
=
\sum_{a\in\F_p}\chi(a)\zeta^a,
\]
and we put
\[
\tau_p=\tau(\chi_p).
\]
Our general references are \cite{IrelandRosen,Davenport}.

\subsection{Gauss sums and quadratic reciprocity}

The basic transformation law for Gauss sums is simultaneously a
Fourier identity and an explicit instance of Hilbert's Theorem~90.

\begin{lemma}\label{lem:gauss}
Let $\chi$ be a nontrivial character of $\F_p^\times$. Then:
\begin{enumerate}
\item
\[
\sigma_a(\tau(\chi))
=
\overline{\chi}(a)\tau(\chi),
\qquad
a\in\F_p^\times;
\]
\item
\[
\tau(\chi)\tau(\overline\chi)
=
\chi(-1)p,
\qquad
|\tau(\chi)|^2=p;
\]
\item in particular,
\[
\tau_p^2
=
\chi_p(-1)p
=
(-1)^{(p-1)/2}p.
\]
\end{enumerate}
\end{lemma}

\begin{proof}
For the first assertion, the substitution $y=ax$ gives
\[
\begin{aligned}
\sigma_a(\tau(\chi))
&=
\sum_x\chi(x)\zeta^{ax} \\
&=
\sum_y\chi(a^{-1}y)\zeta^y \\
&=
\overline\chi(a)\tau(\chi).
\end{aligned}
\]

For the second,
\[
\tau(\chi)\tau(\overline\chi)
=
\sum_{x,y\neq0}
\chi(xy^{-1})\zeta^{x+y}.
\]
Writing $x=cy$ gives
\[
\sum_{c\neq0}\chi(c)
\sum_{y\neq0}\zeta^{(c+1)y}.
\]
The inner sum equals $p-1$ when $c=-1$ and $-1$ otherwise. Since
$\sum_c\chi(c)=0$, the result is
\[
\tau(\chi)\tau(\overline\chi)=\chi(-1)p.
\]
Moreover,
\[
\overline{\tau(\chi)}
=
\chi(-1)\tau(\overline\chi),
\]
and therefore
\[
|\tau(\chi)|^2=p.
\]
The last assertion follows by taking
$\chi=\chi_p=\overline{\chi_p}$.
\end{proof}

The transformation law in Lemma~\ref{lem:gauss} has a direct
cohomological interpretation. The map
\[
c:G\longrightarrow\{\pm1\}\subset K_p^\times,
\qquad
c(\sigma_a)=\chi_p(a),
\]
is a $1$-cocycle, since $G$ acts trivially on $\{\pm1\}$. By
Lemma~\ref{lem:gauss},
\[
c(\sigma_a)
=
\frac{\sigma_a(\tau_p)}{\tau_p}.
\]
Thus $\tau_p$ gives an explicit trivialisation of $c$ in
\[
H^1(G,K_p^\times).
\]
Hilbert's Theorem~90 guarantees the existence of such a
trivialisation; the Gauss sum constructs one explicitly.

\begin{remark}
The normalised Gauss sum satisfies
\[
\left(\frac{\tau_p}{\sqrt p}\right)^2
=
(-1)^{(p-1)/2}.
\]
When $p\equiv3\pmod4$, the normalised sum is $\pm i$, and neither $i$
nor $\sqrt p$ lies in $K_p$, although $\tau_p=\pm i\sqrt p=\pm\sqrt{-p}$
does. The unnormalised Gauss sum $\tau_p\in K_p^\times$ is therefore the
natural Hilbert's Theorem~90 witness.
\end{remark}

The same Galois transformation law leads directly to quadratic
reciprocity.

\begin{theorem}[Quadratic reciprocity]\label{thm:QR}
For distinct odd primes $p$ and $q$,
\[
\leg pq\leg qp
=
(-1)^{\frac{p-1}{2}\frac{q-1}{2}}.
\]
\end{theorem}

\begin{proof}
Let $\mathfrak q$ be a prime of $\Z[\zeta]$ above $q$. Since
$q\neq p$, the extension $K_p/\Q$ is unramified at $q$, and the
Frobenius at $\mathfrak q$ acts on $\zeta$ as
\[
\zeta\longmapsto\zeta^q.
\]
Thus
\[
\tau_p^q
\equiv
\sigma_q(\tau_p)
=
\chi_p(q)\tau_p
\pmod{\mathfrak q}.
\]

On the other hand, using
\[
\tau_p^2=(-1)^{(p-1)/2}p,
\]
we obtain
\[
\begin{aligned}
\tau_p^q
&=
\tau_p(\tau_p^2)^{(q-1)/2} \\
&=
\tau_p
(-1)^{\frac{p-1}{2}\frac{q-1}{2}}
p^{(q-1)/2}.
\end{aligned}
\]
Euler's criterion gives
\[
p^{(q-1)/2}
\equiv
\leg pq
\pmod q,
\]
and hence
\[
\tau_p^q
\equiv
(-1)^{\frac{p-1}{2}\frac{q-1}{2}}
\leg pq\,\tau_p
\pmod{\mathfrak q}.
\]
Since $\tau_p^2=\pm p$ is prime to $q$, the element $\tau_p$ is
invertible modulo $\mathfrak q$. Cancelling $\tau_p$ gives
\[
\leg qp
=
(-1)^{\frac{p-1}{2}\frac{q-1}{2}}
\leg pq,
\]
which is the quadratic reciprocity law.
\end{proof}

Thus the classical proof combines the Frobenius congruence and
Euler's criterion with the Galois equivariance of the Gauss sum.
From the present point of view, the additional feature is that the
same Gauss sum is the explicit coboundary witness arising from
Hilbert's Theorem~90.

The connection with circulants is equally direct. A character,
viewed as a function on the additive group $\F_p$, has finite
Fourier transform given by its Gauss sums. Consequently, circulants
whose first rows are built from multiplicative characters have
spectra described by Gauss and Jacobi sums.

\begin{proposition}\label{prop:gauss-circulant}
Let $\chi,\chi_1,\chi_2$ be nontrivial characters of
$\F_p^\times$.

\begin{enumerate}
\item
The circulant with first row
\[
(\chi(j))_{j\in\F_p}
\]
has eigenvalues
\[
\lambda_0=0,
\qquad
\lambda_k=\overline\chi(k)\tau(\chi),
\quad k\neq0.
\]

\item
Let
\[
m_j
=
\sum_{a\in\F_p}
\chi_1(a)\chi_2(j-a).
\]
The circulant with first row $(m_j)$ has eigenvalues $\lambda_0=0$ and
\[
\lambda_k
=
\overline{\chi_1\chi_2}(k)
\tau(\chi_1)\tau(\chi_2),
\qquad k\neq0.
\]
If $\chi_1\chi_2\neq1$, then
\[
\tau(\chi_1)\tau(\chi_2)
=
J(\chi_1,\chi_2)\tau(\chi_1\chi_2),
\]
where
\[
J(\chi_1,\chi_2)
=
\sum_a\chi_1(a)\chi_2(1-a)
\]
is the Jacobi sum.
\end{enumerate}
\end{proposition}

\begin{proof}
By \eqref{eq:fourier-eig},
\[
\lambda_k
=
\sum_j\chi(j)\zeta^{jk}.
\]
For $k\neq0$, Lemma~\ref{lem:gauss} gives
\[
\lambda_k
=
\sigma_k(\tau(\chi))
=
\overline\chi(k)\tau(\chi),
\]
while
\[
\lambda_0=\sum_j\chi(j)=0.
\]
This proves the first assertion.

For the second, the sequence $(m_j)$ is the additive convolution of
$\chi_1$ and $\chi_2$. Its finite Fourier transform is therefore
the product of their Fourier transforms. For $k=0$ this product is
$\bigl(\sum_a\chi_1(a)\bigr)\bigl(\sum_b\chi_2(b)\bigr)=0$, and for
$k\neq0$ the first part gives
\[
\lambda_k
=
\overline{\chi_1\chi_2}(k)
\tau(\chi_1)\tau(\chi_2).
\]
The identity
\[
\tau(\chi_1)\tau(\chi_2)
=
J(\chi_1,\chi_2)\tau(\chi_1\chi_2)
\]
when $\chi_1\chi_2\neq1$ is the classical Gauss--Jacobi relation;
see \cite[Ch.~8]{IrelandRosen}.
\end{proof}

\begin{example}
For $p=5$ and $\chi=\chi_5$, one has
\[
\tau(\chi_5)=\sqrt5,
\]
and the circulant with first row
\[
(0,1,-1,-1,1)
\]
is
\[
C_\chi=
\begin{pmatrix}
0&1&-1&-1&1\\
1&0&1&-1&-1\\
-1&1&0&1&-1\\
-1&-1&1&0&1\\
1&-1&-1&1&0
\end{pmatrix}.
\]
Its characteristic polynomial is
\[
\det(XI-C_\chi)
=
X(X-\sqrt5)^2(X+\sqrt5)^2.
\]
\end{example}

For a primitive root $g$, the $g$-circulant with the same first row
has, by Theorem~\ref{thm:gcirc-general}, characteristic polynomial
\[
X\Bigl(X^{p-1}-\prod_{k=1}^{p-1}\lambda_k\Bigr),
\]
since $t=\sum_j\chi(j)=0$. Here
\[
\prod_{k=1}^{p-1}\lambda_k
=
\Bigl(\prod_{k=1}^{p-1}\overline\chi(k)\Bigr)\tau(\chi)^{p-1}
=
\overline\chi(-1)\,\tau(\chi)^{p-1}
=
\chi(-1)\,\tau(\chi)^{p-1},
\]
because $\prod_{k\in\F_p^\times}k=-1$ by Wilson's theorem. When $\chi$
is not quadratic, the first row has entries in $\Q(\zeta_{p-1})$, and
this product is the relative norm
$\Nm_{\Q(\zeta_p,\zeta_{p-1})/\Q(\zeta_{p-1})}(\tau(\chi))$; for
$\chi=\chi_p$ it is $\Nm_{K_p/\Q}(\tau_p)=\chi_p(-1)\tau_p^{p-1}
=\chi_p(-1)\bigl(\chi_p(-1)p\bigr)^{(p-1)/2}$.
Thus ordinary circulants see the individual Gauss sums as Fourier
eigenvalues, whereas the primitive-root $g$-circulant collects them
into their orbit norm.

\subsection{Cyclotomic logarithms and Dirichlet
\texorpdfstring{$L$}{L}-values}
\label{subsec:L1}

The cyclotomic element $u=f(\zeta)$ governs determinants through its
norm. Passing from multiplicative norms to logarithms of absolute
values leads instead to regulator-type quantities, and these are
naturally expressed through values of Dirichlet $L$-functions at
$s=1$. This gives an analytic counterpart to the finite
Fourier-theoretic identities above.

A Dirichlet character modulo $p$ is a homomorphism
\[
\psi:(\Z/p\Z)^\times\longrightarrow\C^\times,
\]
extended periodically to $\Z$ and by $\psi(n)=0$ when $p\mid n$.
It is called even if $\psi(-1)=1$ and odd if $\psi(-1)=-1$. Its
Dirichlet $L$-function is
\begin{equation}\label{eq:L-def}
L(s,\psi)
=
\sum_{n=1}^{\infty}\frac{\psi(n)}{n^s}
=
\prod_{q\ {\rm prime}}
\left(1-\psi(q)q^{-s}\right)^{-1},
\qquad
\Re s>1.
\end{equation}
If $\psi$ is nontrivial, its partial sums are bounded, since the sum
over a complete residue system modulo $p$ vanishes. By partial
summation, the Dirichlet series converges for $\Re s>0$, and in
particular
\[
L(1,\psi)
=
\sum_{n=1}^{\infty}\frac{\psi(n)}{n}
\]
converges conditionally.

The relation between these values and cyclotomic logarithms is the
following.

\begin{proposition}\label{prop:L1}
Let $p$ be an odd prime,
\[
\zeta=e^{2\pi i/p},
\]
and let $\psi$ be a nontrivial Dirichlet character modulo $p$, with
Gauss sum
\[
\tau(\psi)
=
\sum_{a=1}^{p-1}\psi(a)\zeta^a.
\]
Then:

\begin{enumerate}
\item if $\psi$ is even,
\begin{equation}\label{eq:L1-even}
L(1,\psi)
=
-\frac{\tau(\psi)}{p}
\sum_{a=1}^{p-1}
\overline\psi(a)\log|1-\zeta^a|;
\end{equation}

\item if $\psi$ is odd,
\begin{equation}\label{eq:L1-odd}
L(1,\psi)
=
\frac{\pi i\,\tau(\psi)}{p^2}
\sum_{a=1}^{p-1}\overline\psi(a)a.
\end{equation}
\end{enumerate}
\end{proposition}

Before proving the proposition, let us indicate the meaning of the
even formula. The quantities
\[
1-\zeta^a,\qquad 1\leq a\leq p-1,
\]
are cyclotomic numbers, and their quotients
\[
\frac{1-\zeta^a}{1-\zeta}
\]
are cyclotomic units. Moreover,
\[
\log|1-\zeta^a|
=
\log\left(2\sin\frac{\pi a}{p}\right),
\]
and
\[
\prod_{a=1}^{p-1}(1-\zeta^a)=\Phi_p(1)=p,
\]
so that
\[
\sum_{a=1}^{p-1}\log|1-\zeta^a|=\log p.
\]
Formula~\eqref{eq:L1-even} says that, up to the algebraic factor
$-\tau(\psi)/p$, the number $L(1,\psi)$ is the
$\overline\psi$-component of this vector of cyclotomic logarithms.
This is the same logarithmic structure that enters the regulator of
the maximal real subfield $\Q(\zeta_p)^+$.

\begin{proof}
We begin with the finite Fourier expansion of $\psi$. For every
$n\in\Z$,
\begin{equation}\label{eq:psi-fourier}
\sum_{a=1}^{p-1}
\overline\psi(a)\zeta^{an}
=
\psi(n)\tau(\overline\psi).
\end{equation}
Indeed, if $p\nmid n$, the substitution $b=an$ gives
\[
\begin{aligned}
\sum_{a=1}^{p-1}\overline\psi(a)\zeta^{an}
&=
\sum_{b=1}^{p-1}
\overline\psi(bn^{-1})\zeta^b \\
&=
\psi(n)\tau(\overline\psi).
\end{aligned}
\]
If $p\mid n$, both sides vanish, since $\psi$ is nontrivial and
\[
\sum_{a=1}^{p-1}\overline\psi(a)=0.
\]
By Lemma~\ref{lem:gauss},
\[
\tau(\psi)\tau(\overline\psi)
=
\psi(-1)p,
\]
and hence
\[
\psi(n)
=
\frac{1}{\tau(\overline\psi)}
\sum_{a=1}^{p-1}\overline\psi(a)\zeta^{an},
\qquad
\frac{1}{\tau(\overline\psi)}
=
\frac{\psi(-1)\tau(\psi)}{p}.
\]

Substitution into the Dirichlet series gives
\[
L(1,\psi)
=
\frac{\psi(-1)\tau(\psi)}{p}
\sum_{a=1}^{p-1}\overline\psi(a)
\sum_{n=1}^{\infty}\frac{\zeta^{an}}{n}.
\]
For $|z|\leq1$, $z\neq1$, Abel's theorem gives
\[
\sum_{n=1}^{\infty}\frac{z^n}{n}
=
-\operatorname{Log}(1-z),
\]
where $\operatorname{Log}$ denotes the principal branch. Thus
\[
L(1,\psi)
=
-\frac{\psi(-1)\tau(\psi)}{p}
\sum_{a=1}^{p-1}
\overline\psi(a)\operatorname{Log}(1-\zeta^a).
\]

Writing
\[
\theta=\frac{2\pi a}{p},
\]
we have
\[
1-e^{i\theta}
=
2\sin\frac{\theta}{2}\,
e^{i(\theta-\pi)/2},
\]
and therefore
\[
\operatorname{Log}(1-\zeta^a)
=
\log|1-\zeta^a|
+
\pi i\left(\frac ap-\frac12\right).
\]
Consequently,
\[
L(1,\psi)
=
-\frac{\psi(-1)\tau(\psi)}{p}
\sum_{a=1}^{p-1}\overline\psi(a)
\left[
\log\left(2\sin\frac{\pi a}{p}\right)
+
\pi i\left(\frac ap-\frac12\right)
\right].
\]

Under $a\mapsto p-a$, the logarithmic term is invariant, whereas
the argument term changes sign. At the same time,
\[
\overline\psi(p-a)
=
\psi(-1)\overline\psi(a).
\]
Thus, if $\psi$ is even, the argument terms cancel and we obtain
\[
L(1,\psi)
=
-\frac{\tau(\psi)}{p}
\sum_{a=1}^{p-1}
\overline\psi(a)\log|1-\zeta^a|,
\]
which is \eqref{eq:L1-even}.

If $\psi$ is odd, the logarithmic terms cancel. Since
\[
\sum_{a=1}^{p-1}\overline\psi(a)=0,
\]
the constant term $-\tfrac12$ also disappears, leaving
\[
L(1,\psi)
=
\frac{\pi i\,\tau(\psi)}{p^2}
\sum_{a=1}^{p-1}\overline\psi(a)a,
\]
which is \eqref{eq:L1-odd}.
\end{proof}

\begin{remark}
Formula~\eqref{eq:L1-even} is
\cite[Thm.~4.9]{Washington}. For odd $\psi$, formula
\eqref{eq:L1-odd} shows that $L(1,\psi)/\pi$ is algebraic and is
expressed in terms of the generalised Bernoulli number
\[
B_{1,\overline\psi}
=
\frac1p
\sum_{a=1}^{p-1}\overline\psi(a)a.
\]
For even characters, the corresponding information is carried by
logarithms of cyclotomic units.
\end{remark}

A concrete example illustrates the even case beyond quadratic
characters. Let $p=7$. The integer $3$ is a primitive root modulo
$7$, with
\[
3^0,\dots,3^5
\equiv
1,3,2,6,4,5\pmod7.
\]
Let
\[
\omega=e^{2\pi i/3}
\]
and define the cubic character by
\[
\psi(3^k)=\omega^k.
\]
Then
\[
\begin{array}{c|cccccc}
a&1&2&3&4&5&6\\ \hline
\psi(a)&1&\omega^2&\omega&\omega&\omega^2&1\\
\overline\psi(a)&1&\omega&\omega^2&\omega^2&\omega&1
\end{array}
\]
and $\psi(-1)=1$, so $\psi$ is even.

Put
\[
\ell_a
=
\log\left(2\sin\frac{\pi a}{7}\right).
\]
Numerically,
\[
\ell_1\approx-0.141831,
\qquad
\ell_2\approx0.447031,
\qquad
\ell_3\approx0.667755,
\]
with
\[
\ell_{7-a}=\ell_a,
\qquad
\ell_1+\ell_2+\ell_3=\frac12\log7.
\]
Pairing $a$ with $7-a$ gives
\[
\sum_{a=1}^{6}\overline\psi(a)\ell_a
=
2\bigl(
\ell_1+\omega\ell_2+\omega^2\ell_3
\bigr),
\]
and hence
\[
L(1,\psi)
=
-\frac{2\tau(\psi)}7
\bigl(
\ell_1+\omega\ell_2+\omega^2\ell_3
\bigr).
\]
The Gauss sum is
\[
\tau(\psi)
=
\zeta+\omega^2\zeta^2+\omega\zeta^3
+\omega\zeta^4+\omega^2\zeta^5+\zeta^6
\]
and numerically
\[
\tau(\psi)
\approx
2.370469-1.175106\,i,
\qquad
|\tau(\psi)|^2=7.
\]
Thus
\[
L(1,\psi)
\approx
0.537747-0.105298\,i.
\]

The same logarithmic identity applies directly to cyclotomic
elements. Let
\[
u
=
\prod_{a=1}^{p-1}
(1-\zeta^a)^{n_a},
\qquad
n_a\in\Z,
\]
and let $\psi$ be even and nontrivial. Since
\[
\log|\sigma_b(u)|
=
\sum_a n_a\log|1-\zeta^{ab}|,
\]
the substitution $c=ab$ gives
\[
\begin{aligned}
\sum_{b\in(\Z/p\Z)^\times}
\overline\psi(b)\log|\sigma_b(u)|
&=
\sum_a n_a\psi(a)
\sum_c\overline\psi(c)\log|1-\zeta^c| \\
&=
-\frac{pL(1,\psi)}{\tau(\psi)}
\sum_{a=1}^{p-1}n_a\psi(a),
\end{aligned}
\]
by \eqref{eq:L1-even}.

The distinction between the two levels should be kept clear.
Circulant spectra are governed by finite character sums, whereas
cyclotomic logarithms are governed by $L(1,\psi)$. The former are
algebraic and finite Fourier-theoretic; the latter are logarithmic
and regulator-theoretic. In particular, the orbit norm
\[
\Nm_{K_p/\Q}(u)
\]
is not itself an $L$-value.

Finally, two classical Gauss-sum identities display the same
orbit-norm pattern that has appeared throughout this paper. The
identity
\[
\tau(\chi)\tau(\overline\chi)
=
\chi(-1)p
\]
is a product over the two-element orbit
\[
\{\chi,\overline\chi\}
\]
of the involution $\chi\mapsto\overline\chi$. More generally, the
Hasse--Davenport relation compares Gauss sums over $\F_p$ and its
finite extensions. If
\[
\chi'
=
\chi\circ\Nm_{\F_{p^n}/\F_p},
\]
then
\[
-\tau(\chi')
=
\bigl(-\tau(\chi)\bigr)^n,
\]
or equivalently,
\[
\tau(\chi')
=
(-1)^{n-1}\tau(\chi)^n.
\]
These formulas provide a finite-field counterpart to the
orbit-norm mechanism governing the $g$-circulant constructions
above.

\section{Cyclotomic norms, resultants, and a translation cocycle}
\label{sec:cyclotomic}

Throughout this section $p$ is an odd prime,
\[
\zeta=\zeta_p=e^{2\pi i/p},
\qquad
K_p=\Q(\zeta),
\]
and $f\in\Q[X]$. The norm of $f(\zeta)$ admits an immediate
interpretation as a resultant. Since
\[
\Phi_p(X)
=
\prod_{a=1}^{p-1}(X-\zeta^a)
\]
is monic, we have
\[
\Nm_{K_p/\Q}(f(\zeta))
=
\prod_{a=1}^{p-1}f(\zeta^a)
=
\Res(\Phi_p,f).
\]

More explicitly, suppose that
\[
f(X)=c\prod_{i=1}^d(X-\alpha_i)
\]
over an algebraic closure. Since $p-1$ is even,
\[
\prod_{a=1}^{p-1}(\zeta^a-\alpha)
=
\prod_{a=1}^{p-1}(\alpha-\zeta^a)
=
\Phi_p(\alpha),
\]
and hence
\begin{equation}\label{eq:norm-roots}
\Nm_{K_p/\Q}(f(\zeta))
=
c^{p-1}\prod_{i=1}^d\Phi_p(\alpha_i).
\end{equation}
Applying the same identity to the translated polynomial
$f(X-1)$ gives
\[
\Nm_{K_p/\Q}(f(\zeta-1))
=
c^{p-1}\prod_{i=1}^d\Phi_p(\alpha_i+1).
\]
Thus translation by $1$ on the argument of $f$ becomes translation
by $1$ on its roots inside the cyclotomic factors.

\begin{proposition}[Cyclotomic ratio]\label{prop:ratio}
If $f(\zeta)\neq0$, then
\[
\frac{\Nm_{K_p/\Q}(f(\zeta-1))}
     {\Nm_{K_p/\Q}(f(\zeta))}
=
\prod_{i=1}^d
\frac{\Phi_p(\alpha_i+1)}
     {\Phi_p(\alpha_i)}
=
\frac{\Res(\Phi_p(X),f(X-1))}
     {\Res(\Phi_p,f)}.
\]
\end{proposition}

\begin{proof}
The first equality follows immediately from
\eqref{eq:norm-roots} and its translated form. For the second, use
\[
\Nm_{K_p/\Q}(f(\zeta))
=
\Res(\Phi_p,f)
\]
and
\[
\Nm_{K_p/\Q}(f(\zeta-1))
=
\Res(\Phi_p(X),f(X-1)).
\]
\end{proof}

The translation $f(X)\mapsto f(X-1)$ also has a simple
coefficient-theoretic interpretation. If
\[
f(X)=\sum_{k=0}^d a_kX^k
\]
and
\[
f(X-1)=\sum_{j=0}^d b_jX^j,
\]
then
\[
b_j
=
\sum_{k\geq j}
\binom{k}{j}(-1)^{k-j}a_k.
\]
Thus the coefficients $(b_j)$ are obtained from $(a_j)$ by the
signed binomial transform, and
\[
f(\zeta^a-1)
=
\sum_jb_j\zeta^{aj}
=
\sum_{r\in\Z/p\Z}\Bigl(\sum_{j\equiv r\ (\mathrm{mod}\ p)}b_j\Bigr)\zeta^{ar},
\]
the inner sums being needed only when $d\ge p$.
The translated cyclotomic values are therefore the finite Fourier
transform of the signed binomial transform of the coefficient
sequence. Proposition~\ref{prop:ratio} may consequently be viewed
as comparing the determinants, on the nonconstant Fourier modes, of
the $p\times p$ circulants attached to the reductions of $(a_j)$ and
$(b_j)$ modulo $p$.

There is also a Galois-cohomological interpretation of the same
ratio. Fix a generator
\[
\sigma\in\Gal(K_p/\Q)
\]
and put
\[
R
=
\frac{f(\zeta-1)}{f(\zeta)}
\in K_p^\times.
\]
If
\[
\Nm_{K_p/\Q}(f(\zeta-1))
=
\Nm_{K_p/\Q}(f(\zeta)),
\]
then
\[
\Nm_{K_p/\Q}(R)=1.
\]
Hilbert's Theorem~90 therefore gives an element
$y\in K_p^\times$ such that
\[
R=\frac{y}{\sigma(y)}.
\]
Equivalently,
\[
\frac{f(\zeta-1)}{f(\zeta)}
=
\frac{y}{\sigma(y)}.
\]

By Proposition~\ref{prop:ratio}, the norm-equality hypothesis is
equivalent to
\[
\prod_{i=1}^d\Phi_p(\alpha_i+1)
=
\prod_{i=1}^d\Phi_p(\alpha_i).
\]
This condition depends on $f$ and is not automatic. The conclusion
is therefore conditional but precise: whenever translation by $1$
preserves the cyclotomic norm of $f$, the discrepancy between
$f(\zeta-1)$ and $f(\zeta)$ is a Galois coboundary.

The same translation has a particularly simple local description at
the unique ramified rational prime $p$.

\begin{proposition}\label{prop:padic}
For $\alpha\in\Z_p$,
\[
v_p(\Phi_p(\alpha))
=
\begin{cases}
1, & \alpha\equiv1\pmod p,\\
0, & \alpha\not\equiv1\pmod p.
\end{cases}
\]
Consequently, if
\[
R_p(\alpha)
=
\frac{\Phi_p(\alpha+1)}{\Phi_p(\alpha)},
\]
then
\[
v_p(R_p(\alpha))
=
\begin{cases}
+1, & \alpha\equiv0\pmod p,\\
-1, & \alpha\equiv1\pmod p,\\
0,  & \text{otherwise}.
\end{cases}
\]
\end{proposition}

\begin{proof}
Suppose first that
\[
\alpha\not\equiv1\pmod p.
\]
Then $\alpha-1$ is a $p$-adic unit. Since
\[
\alpha^p\equiv\alpha\pmod p,
\]
we obtain
\[
\Phi_p(\alpha)
=
\frac{\alpha^p-1}{\alpha-1}
\equiv
\frac{\alpha-1}{\alpha-1}
\equiv1\pmod p.
\]
Hence
\[
v_p(\Phi_p(\alpha))=0.
\]

Now suppose that
\[
\alpha\equiv1\pmod p.
\]
Write
\[
\alpha=1+pw,
\qquad
w\in\Z_p.
\]
Using
\[
\Phi_p(\alpha)
=
1+\alpha+\cdots+\alpha^{p-1},
\]
and reducing modulo $p^2$, we have
\[
\alpha^j
=
(1+pw)^j
\equiv
1+jpw
\pmod{p^2}.
\]
Therefore
\[
\begin{aligned}
\Phi_p(\alpha)
&\equiv
\sum_{j=0}^{p-1}(1+jpw) \pmod{p^2}\\
&=
p
+
pw\frac{p(p-1)}2
\equiv
p
\pmod{p^2}.
\end{aligned}
\]
Thus
\[
v_p(\Phi_p(\alpha))=1.
\]
Applying the result to $\alpha$ and $\alpha+1$ gives
\[
v_p(R_p(\alpha))
=
v_p(\Phi_p(\alpha+1))
-
v_p(\Phi_p(\alpha)),
\]
which yields the three stated cases.
\end{proof}

This local calculation gives a root-theoretic description of the
valuation of the cyclotomic ratio. Suppose that the roots
$\alpha_1,\dots,\alpha_d$ of $f$ are $p$-adic integers. From
\eqref{eq:norm-roots} and Proposition~\ref{prop:padic} we obtain
\[
\begin{aligned}
v_p\left(
\frac{\Nm_{K_p/\Q}(f(\zeta-1))}
     {\Nm_{K_p/\Q}(f(\zeta))}
\right)
&=
\sum_{i=1}^d
\left(
v_p(\Phi_p(\alpha_i+1))
-
v_p(\Phi_p(\alpha_i))
\right)\\
&=
\#\{i:\alpha_i\equiv0\pmod p\}
-
\#\{i:\alpha_i\equiv1\pmod p\},
\end{aligned}
\]
where the roots are counted with multiplicity.

Thus the same translation
\[
X\longmapsto X-1
\]
admits three compatible descriptions. At the algebraic level it
produces a ratio of cyclotomic resultants; at the Galois level,
equality of the two norms makes this ratio a Hilbert's Theorem~90 coboundary;
and at the $p$-adic level, its valuation measures the net displacement
of roots between the residue classes $0$ and $1$. These are different
manifestations of the same cyclotomic norm comparison.

\section{Cyclic algebras and the reduced characteristic polynomial}
\label{sec:algebras}

Let $L/K$ be a finite Galois extension with group $G$, $|G|=n$. For a
$2$-cocycle $(a_{\sigma,\tau})\in Z^2(G,L^\times)$, the crossed product
\[
(L/K,G,a)=\bigoplus_{\sigma\in G}Lu_\sigma,
\]
with multiplication determined by
\[
u_\sigma\lambda=\sigma(\lambda)u_\sigma,
\qquad
u_\sigma u_\tau=a_{\sigma,\tau}u_{\sigma\tau}
\qquad(\lambda\in L,\ \sigma,\tau\in G),
\]
is a central simple $K$-algebra of degree $n$. The assignment
$a\mapsto(L/K,G,a)$ induces an isomorphism
\[
H^2(G,L^\times)\cong\Br(L/K)=\ker\bigl(\Br(K)\to\Br(L)\bigr)
\]
onto the subgroup of $\Br(K)$ split by $L$
\cite{GilleSzamuely,SerreLocal}.

When $G=\langle\sigma\rangle$ is cyclic, the construction depends on a
single parameter.

\begin{definition}
Let $L/K$ be cyclic of degree $n$ with generator $\sigma$, and let
$a\in K^\times$. The \emph{cyclic algebra} $A=(L/K,\sigma,a)$ is the
$K$-algebra generated by $L$ and an element $\theta$ subject to
\[
\theta\lambda=\sigma(\lambda)\theta\quad(\lambda\in L),
\qquad
\theta^n=a.
\]
\end{definition}

\begin{proposition}\label{prop:cyclic-basic}
Let $A=(L/K,\sigma,a)$.
\begin{enumerate}
\item $A=L\oplus L\theta\oplus\cdots\oplus L\theta^{n-1}$ is free of rank
$n$ as a left $L$-vector space, so that $\dim_KA=n^2$, and $A$ is
central simple over $K$.
\item Under the periodicity isomorphism
\[
H^2(\langle\sigma\rangle,L^\times)\cong\Hh^0(\langle\sigma\rangle,L^\times)
=K^\times/\Nm_{L/K}(L^\times),
\]
the class of $(L/K,\sigma,a)$ corresponds to the class of $a$. Hence
$(L/K,\sigma,a)\cong(L/K,\sigma,a')$ if and only if
$a/a'\in\Nm_{L/K}(L^\times)$, and $A$ is split if and only if
$a\in\Nm_{L/K}(L^\times)$.
\item The map
\[
K^\times/\Nm_{L/K}(L^\times)\longrightarrow\Br(K),
\qquad
a\longmapsto[(L/K,\sigma,a)],
\]
is an injective homomorphism with image $\Br(L/K)$.
\end{enumerate}
\end{proposition}

\begin{proof}
Assertion (i) is \cite[Prop.~2.5.2]{GilleSzamuely}. The cyclic algebra is
the crossed product attached to the cocycle
\[
a_{\sigma^i,\sigma^j}
=
\begin{cases}
1,& i+j<n,\\
a,& i+j\ge n,
\end{cases}
\qquad 0\le i,j<n,
\]
with $u_{\sigma^i}=\theta^i$. Assertions (ii) and (iii) then follow from
the periodicity of the cohomology of cyclic groups
\cite{SerreLocal}, \cite[Ch.~2]{GilleSzamuely}.
\end{proof}

\subsection{The reduced characteristic polynomial}

The weighted cyclic calculation of the preceding sections takes place
verbatim inside $A$.

\begin{theorem}[Theorem~C]\label{thm:Prd}
Let $A=(L/K,\sigma,a)$ and $\alpha\in L^\times$. Then
\[
\Prd_A(\alpha\theta,X)=X^n-\Nm_{L/K}(\alpha)\,a,
\qquad
\Nrd_A(\alpha\theta)=(-1)^{n-1}\Nm_{L/K}(\alpha)\,a.
\]
\end{theorem}

\begin{proof}
Put
\[
\Nm_i(\alpha)=\alpha\,\sigma(\alpha)\cdots\sigma^{i-1}(\alpha)\neq0.
\]
Using $\theta\lambda=\sigma(\lambda)\theta$ repeatedly, one finds
\[
(\alpha\theta)^i=\Nm_i(\alpha)\,\theta^i,
\qquad
(\alpha\theta)^n=\Nm_{L/K}(\alpha)\,a.
\]
By Proposition~\ref{prop:cyclic-basic}(i), the elements
$(\alpha\theta)^i$, $0\le i<n$, are linearly independent over $L$, and
hence over $K$. The minimal polynomial of $x=\alpha\theta$ over $K$
therefore has degree at least $n$; since $x$ is annihilated by
$X^n-\Nm_{L/K}(\alpha)a$, this is its minimal polynomial. The reduced
characteristic polynomial is monic of degree $n$ and annihilates $x$,
so it is divisible by the minimal polynomial and hence equal to it.
Finally,
\[
\Nrd_A(x)=(-1)^n\Prd_A(x,0)=(-1)^{n+1}\Nm_{L/K}(\alpha)a
=(-1)^{n-1}\Nm_{L/K}(\alpha)a.
\]
\end{proof}

For $a=1$ we have $A\cong\End_K(L)$, with $\theta$ acting as $\sigma$,
and the reduced characteristic polynomial becomes the ordinary one.
Theorem~\ref{thm:Prd} then reduces to Theorem~\ref{thm:semilinear-cyclic},
and Hilbert's Theorem~90 is the statement that $1$ is an eigenvalue of
$\alpha\theta$ when $\Nm_{L/K}(\alpha)=1$. The $g$-circulant identity of
Theorem~\ref{thm:prim-root} is this split case for $L=K_p$, $K=\Q$,
$\alpha=u=f(\zeta)$, transported to matrices by
Theorem~\ref{thm:gcirc-semilinear}. The three cases are summarised in
the following table.
\medskip

\begin{center}
\begin{tabular}{@{}llll@{}}
\toprule
Setting & $a$ & element & $\Prd(X)$\\
\midrule
split cyclic algebra $\End_K(L)$ & $1$ & $\alpha\theta=f_\alpha$ & $X^n-\Nm_{L/K}(\alpha)$\\
general cyclic algebra & $a\in K^\times$ & $\alpha\theta$ & $X^n-\Nm_{L/K}(\alpha)a$\\
primitive $g$-circulant on $E_2$ & $1$ & $u\sigma$, $u=f(\zeta)$ & $X^{p-1}-\Res(\Phi_p,f)$\\
\bottomrule
\end{tabular}
\end{center}
\medskip

\noindent The simple form of Theorem~\ref{thm:Prd} reflects two features of cyclic
groups. First, left multiplication by $\sigma$ on
$G=\langle\sigma\rangle$ is a single $n$-cycle, so the iterates of
$\alpha\theta$ run through all the components $L\theta^i$; for a
non-cyclic group there are several orbits, exactly as in
Theorem~\ref{thm:OCP}. Second, the $2$-cocycle collapses to the single
parameter $a\in K^\times$, whereas for non-cyclic $G$ the values
accumulated along an orbit depend on more of the cocycle.

\subsection{Arithmetic consequences}

The norm criterion of Proposition~\ref{prop:cyclic-basic} also decides
when a cyclic algebra is a division algebra and determines the order of
its Brauer class.

\begin{proposition}[Wedderburn's criterion]\label{prop:Wedderburn}
Let $A=(L/K,\sigma,a)$ be a cyclic algebra of degree $n$. If
\[
a^m\notin\Nm_{L/K}(L^\times),
\qquad 1\le m<n,
\]
then $A$ is a division algebra. If $n$ is prime, the converse holds.
\end{proposition}

\begin{proof}
The first statement is Wedderburn's norm criterion; see
\cite[Ch.~2]{GilleSzamuely} and \cite[\S15.1]{Pierce}. When $n$ is
prime, a central simple algebra of degree $n$ is either split or a
division algebra, while $(L/K,\sigma,a)$ is split if and only if
$a\in\Nm_{L/K}(L^\times)$. Hence, in prime degree, $A$ is a division
algebra if and only if $a\notin\Nm_{L/K}(L^\times)$. If, moreover,
$a^m\in\Nm_{L/K}(L^\times)$ for some $1\le m<n$, then, since
$a^n=\Nm_{L/K}(a)$ is also a norm and $\gcd(m,n)=1$, the element $a$
itself would be a norm. Hence, when $n$ is prime and $A$ is a division
algebra, $a^m\notin\Nm_{L/K}(L^\times)$ for $1\le m<n$.
\end{proof}

\begin{corollary}\label{cor:period}
The period of $A=(L/K,\sigma,a)$, that is, the order of $[A]$ in
$\Br(K)$, is the least $e\ge1$ with $a^e\in\Nm_{L/K}(L^\times)$.
\end{corollary}

\begin{proof}
By Proposition~\ref{prop:cyclic-basic}(iii),
$[A]^e=[(L/K,\sigma,a^e)]$, and this class is trivial exactly when
$a^e$ is a norm.
\end{proof}

In general one only has $\per(A)\mid\ind(A)$, the two having the same
prime factors. Over local and global fields $\per(A)=\ind(A)$ for every
central simple algebra, but this fails over general fields.

Over local fields these statements become completely explicit. Let $K$
be a non-archimedean local field with uniformiser $\pi$, and let $L/K$
be the unramified extension of degree $n$, with Frobenius $\sigma$.
Every class in $\Br(L/K)$ is represented by $(L/K,\sigma,\pi^m)$ for a
unique $0\le m<n$, and its Hasse invariant is $m/n\in\Q/\Z$
\cite{SerreLocal}.

\begin{proposition}\label{prop:local}
Let $A=(L/K,\sigma,\pi^m)$. Then:
\begin{enumerate}
\item $\Prd_A(\theta,X)=X^n-\pi^m$;
\item $\inv(A)=m/n$ and $\ind(A)=\per(A)=n/\gcd(m,n)$, so that $A$ is a
division algebra if and only if $\gcd(m,n)=1$;
\item if $A$ is a division algebra, then $\Nrd_A\colon A^\times\to K^\times$
is surjective.
\end{enumerate}
\end{proposition}

\begin{proof}
(i) is Theorem~\ref{thm:Prd} with $\alpha=1$. For (ii), since $L/K$ is
unramified,
\[
\Nm_{L/K}(L^\times)=\Oc_K^\times\,\pi^{n\Z},
\]
so $\pi^{me}$ is a norm if and only if $n\mid me$. The least such $e$ is
$n/\gcd(m,n)$, and Corollary~\ref{cor:period} together with
$\ind=\per$ over local fields gives the claim.

For (iii), suppose first that $m=1$. The image of $\Nrd_A$ is a subgroup
of $K^\times$. It contains $\Nrd_A(L^\times)=\Nm_{L/K}(L^\times)\supseteq
\Oc_K^\times$, and it contains $\Nrd_A(\theta)=(-1)^{n-1}\pi$ by
Theorem~\ref{thm:Prd}. Hence it contains $\Oc_K^\times$ and $\pi$, so it
is all of $K^\times$. For general $m$ prime to $n$, choose $k$ with
$mk\equiv1\pmod n$. Since $\theta^k$ satisfies
$\theta^k\lambda=\sigma^k(\lambda)\theta^k$ and $(\theta^k)^n=\pi^{mk}$,
\[
(L/K,\sigma,\pi^m)\cong(L/K,\sigma^k,\pi^{mk})\cong(L/K,\sigma^k,\pi),
\]
the last isomorphism because $\pi^{mk}/\pi\in\pi^{n\Z}$ is a norm. The
case $m=1$, applied with the generator $\sigma^k$, gives the claim.
\end{proof}

Since every central division algebra over a non-archimedean local field
is of the form described in Proposition~\ref{prop:local}, one obtains the
following classical consequence.

\begin{corollary}[Kneser]\label{cor:Kneser}
For a central division algebra $D$ over a non-archimedean local field
$K$, one has $H^1(K,\SL_1(D))=1$.
\end{corollary}

\begin{proof}
The exact sequence
\[
1\to\SL_1(D)\to D^\times\xrightarrow{\ \Nrd\ }K^\times\to
H^1(K,\SL_1(D))\to H^1(K,\GL_1(D))=1
\]
identifies $H^1(K,\SL_1(D))$ with $K^\times/\Nrd(D^\times)$, which is
trivial by Proposition~\ref{prop:local}(iii).
\end{proof}

For number fields, the corresponding local-to-global statement is the
Hasse norm theorem.

\begin{theorem}[Hasse norm theorem]\label{thm:Hasse-norm}
Let $L/K$ be a cyclic extension of number fields and $c\in K^\times$.
Then $c\in\Nm_{L/K}(L^\times)$ if and only if
$c\in\Nm_{L_w/K_v}(L_w^\times)$ for every place $v$ of $K$ and a place
$w$ of $L$ above $v$.
\end{theorem}

By Proposition~\ref{prop:cyclic-basic}(ii), this is the statement that
$(L/K,\sigma,c)$ is split if and only if it is split at every place.
Every central simple algebra over a number field is cyclic, and the
Albert--Brauer--Hasse--Noether theorem asserts that a central simple
algebra over a number field is split if and only if it is split at
every place \cite{CasselsFrohlich,GilleSzamuely}.

When the ground field contains the appropriate roots of unity, cyclic
algebras admit the familiar presentation as symbol algebras. Assume that
$K$ contains a primitive $n$-th root of unity $\varepsilon$, let
$b\in K^\times$, let $L=K(\beta)$ with $\beta^n=b$ and $[L:K]=n$, and let
$\sigma(\beta)=\varepsilon\beta$. The symbol algebra
$(a,b)_\varepsilon=(L/K,\sigma,a)$ satisfies, by Theorem~\ref{thm:Prd},
\[
\Prd(\beta\theta,X)=X^n-\Nm_{L/K}(\beta)\,a=X^n-(-1)^{n-1}ab,
\]
since
\[
\Nm_{L/K}(\beta)=\prod_{i=0}^{n-1}\varepsilon^i\beta
=\varepsilon^{n(n-1)/2}b=(-1)^{n-1}b.
\]
By the Merkurjev--Suslin theorem, the norm-residue map
\[
K_2^M(K)/n\longrightarrow\Br(K)[n],
\qquad
\{a,b\}\longmapsto[(a,b)_\varepsilon],
\]
is an isomorphism \cite{GilleSzamuely}.

Finally, for the matrix-theoretic questions motivating this paper, the
most useful consequence of the division property is non-vanishing: if
$A$ is a cyclic division algebra of degree $n$, then $\Nrd_A(x)\neq0$
for every $x\neq0$, and the matrices of the regular representation of
nonzero elements have nonzero determinant.

\begin{example}
Let
\[
K=\Q(i),\qquad L=K(\sqrt5)=\Q(i,\sqrt5),
\]
let $\sigma\in\Gal(L/K)$ be defined by $\sigma(\sqrt5)=-\sqrt5$, and
consider $A=(L/K,\sigma,i)$. Let $\mathfrak p=(2+i)$, a prime of $K$ above
$5$. Since $5$ splits in $\Q(i)$, the completion $K_{\mathfrak p}$ is
isomorphic to $\Q_5$, and modulo $\mathfrak p$ one has
\[
i\equiv-2\equiv3\pmod{\mathfrak p},
\]
which is not a square in $\F_5$. On the other hand,
$L_{\mathfrak P}\cong\Q_5(\sqrt5)$ is a ramified quadratic extension of
$\Q_5$, whose norm group is $(-5)^{\Z}\,(\Z_5^\times)^2$; in particular
the residue of the norm of a unit is a square in $\F_5^\times$. Hence $i$
is not a local norm at $\mathfrak p$, and a fortiori not a global norm
from $L^\times$. By Proposition~\ref{prop:Wedderburn}, $A$ is a division
algebra. For
\[
x=\alpha_0+\alpha_1\theta,
\qquad
\theta^2=i,
\qquad
\theta\alpha=\sigma(\alpha)\theta,
\]
its reduced norm is
\[
\Nrd_A(x)=\Nm_{L/K}(\alpha_0)-i\,\Nm_{L/K}(\alpha_1),
\]
and therefore
\[
\Nm_{L/K}(\alpha_0)\neq i\,\Nm_{L/K}(\alpha_1)
\qquad\text{whenever }(\alpha_0,\alpha_1)\neq(0,0).
\]
We note in passing that $L=\Q(\sqrt{-5},\sqrt5)$ is the Hilbert class
field of $\Q(\sqrt{-5})$, whose class number is $2$, whereas $\Q(\sqrt5)$
has class number $1$, even in the narrow sense, its fundamental unit
$(1+\sqrt5)/2$ having norm $-1$.
\end{example}

\section{Tate cohomology and Herbrand quotients}\label{sec:tate}

Let $G=\langle\sigma\rangle$ be cyclic of order $m$, and let $M$ be a
$G$-module. The two distinguished endomorphisms
\[
\Delta=\sigma-1,
\qquad
N_G=1+\sigma+\cdots+\sigma^{m-1}
\]
satisfy
\[
N_G\Delta=\Delta N_G=\sigma^m-1=0.
\]
They therefore define the two-periodic complex
\[
\cdots\xrightarrow{\ \Delta\ }M\xrightarrow{\ N_G\ }M
\xrightarrow{\ \Delta\ }M\xrightarrow{\ N_G\ }M
\xrightarrow{\ \Delta\ }\cdots.
\]
For a cyclic group, this is the standard periodic complex computing
Tate cohomology; see \cite{CartanEilenberg,Brown}. In particular,
\[
\Hh^0(G,M)=\frac{\ker\Delta}{\im N_G}=\frac{M^G}{N_GM},
\qquad
\Hh^{-1}(G,M)=\frac{\ker N_G}{\im\Delta}=\frac{\ker N_G}{(\sigma-1)M},
\]
and, by periodicity,
\[
\Hh^{q+2}(G,M)\cong\Hh^q(G,M)\qquad(q\in\Z).
\]
This description is the cyclic specialisation of the general definition
of Tate cohomology by means of a complete resolution; its advantage here
is that all cohomological information is encoded explicitly by the two
operators $\sigma-1$ and $N_G$. When $M$ is written multiplicatively,
these operators become
\[
\Delta(a)=\frac{\sigma(a)}{a},
\qquad
N_G(a)=a\,\sigma(a)\cdots\sigma^{m-1}(a),
\]
and replacing $\Delta(a)$ by $a/\sigma(a)$ only replaces each coboundary
by its inverse.

\subsection{Permutation modules and Hilbert's Theorem~90}

Let $S$ be a finite $G$-set and $R$ a commutative ring. Since the Tate
complex commutes with direct sums, Proposition~\ref{prop:lin-decomp}
gives
\[
\Hh^q(G,R[S])\cong\bigoplus_{O\in G\backslash S}\Hh^q(G,R[O]).
\]
For a single orbit $O\cong G/H$, with stabiliser $H$ of order $m/\ell$,
Shapiro's lemma gives $\Hh^q(G,R[G/H])\cong\Hh^q(H,R)$ with trivial
action, and for the cyclic group $H$
\[
\Hh^0(H,R)=R/|H|R,
\qquad
\Hh^{-1}(H,R)=R[|H|]=\{r\in R:|H|r=0\}.
\]
The following proposition makes this explicit.

\begin{proposition}\label{prop:orbit-tate}
Let $O=\{e_0,\dots,e_{\ell-1}\}$ be an orbit of length $\ell$, with
$\sigma e_j=e_{j+1}$, so that its stabiliser has order $m/\ell$. Then
\[
\Hh^0(G,R[O])\cong R/(m/\ell)R,
\qquad
\Hh^{-1}(G,R[O])\cong R[m/\ell].
\]
Explicitly, $R[O]^G=R\cdot(e_0+\cdots+e_{\ell-1})$ and
$N_Ge_j=(m/\ell)(e_0+\cdots+e_{\ell-1})$.
\end{proposition}

\begin{proof}
A vector $\sum_ja_je_j$ is fixed exactly when all $a_j$ are equal, and
the norm of $e_j$ visits each point of $O$ exactly $m/\ell$ times. This
gives $\Hh^0$. For $\Hh^{-1}$, write $x=\sum_ja_je_j$. Then
\[
N_Gx=\frac m\ell\Bigl(\sum_ja_j\Bigr)(e_0+\cdots+e_{\ell-1}),
\]
while $(\sigma-1)R[O]$ is exactly the set of $x$ with $\sum_ja_j=0$,
since it is spanned by the differences $e_{j+1}-e_j$. Hence the map
$x\mapsto\sum_ja_j$ induces an isomorphism
\[
\ker N_G/\im\Delta\xrightarrow{\ \sim\ }\{c\in R:(m/\ell)c=0\},
\]
surjectivity being given by $c\mapsto ce_0$.
\end{proof}

\begin{corollary}\label{cor:perm-vanish}
If $K$ is a field whose characteristic does not divide the order $m/\ell$
of any stabiliser, then $\Hh^q(G,K[S])=0$ for all $q$. In particular
this holds whenever $\operatorname{char}K\nmid m$. For free orbits
($\ell=m$) the vanishing holds over every ring.
\end{corollary}

For multiplicative Galois modules the same complex recovers Hilbert's
Theorem~90. Let $L/K$ be cyclic with $G=\Gal(L/K)$. On $L^\times$ the
group-ring norm is the field norm, and Corollary~\ref{cor:H90} says
\[
\Hh^{-1}(G,L^\times)=\frac{\ker\Nm_{L/K}}{\{b/\sigma(b):b\in L^\times\}}=1.
\]
By periodicity $\Hh^{-1}\cong\Hh^1=H^1$, so this is
$H^1(G,L^\times)=1$. The orbit version, Theorem~\ref{thm:orbitH90}, is
the vanishing of $H^1$ for the coinduced module of weights on a free
orbit, and is therefore formal. The field version is not formal: it
rests on Dedekind independence, through
Theorem~\ref{thm:semilinear-cyclic}.

\subsection{Herbrand quotients and determinant Euler characteristics}
\label{subsec:herbrand}

When the two Tate groups in one period are finite, their relative size
is measured by the Herbrand quotient.

\begin{definition}
If $\Hh^0(G,M)$ and $\Hh^{-1}(G,M)$ are finite, the \emph{Herbrand
quotient} of $M$ is
\[
h_G(M)
=
\frac{|\Hh^0(G,M)|}{|\Hh^{-1}(G,M)|}
=
\frac{|M^G/N_GM|}{|\ker N_G/(\sigma-1)M|}.
\]
\end{definition}

Since the Tate complex is two-periodic, it has no ordinary alternating
sum of dimensions; the Herbrand quotient is its multiplicative Euler
characteristic over one period. In arithmetic applications it measures
the imbalance between fixed classes modulo norms and norm-zero classes
modulo coboundaries, and this imbalance is precisely what enters
norm-index and class-number computations for cyclic extensions. A
classical manifestation is Chevalley's ambiguous class number formula,
Theorem~\ref{thm:ambiguous} below, in which the Herbrand quotient of
the unit group packages the contribution of the unit norm index; see
\cite{Lemmermeyer13}.

\begin{theorem}\label{thm:herbrand-mult}
\begin{enumerate}
\item If $0\to M_1\to M_2\to M_3\to0$ is an exact sequence of
$G$-modules and two of the three Herbrand quotients are defined, then
so is the third, and
\[
h_G(M_2)=h_G(M_1)\,h_G(M_3).
\]
\item If $M$ is finite, then $h_G(M)=1$.
\item If $h_G(M_1)$ and $h_G(M_2)$ are defined, then
$h_G(M_1\oplus M_2)=h_G(M_1)h_G(M_2)$.
\end{enumerate}
\end{theorem}

\begin{proof}
(i) The long exact sequence of Tate cohomology is, by periodicity, an
exact hexagon
\[
\Hh^0(M_1)\to\Hh^0(M_2)\to\Hh^0(M_3)\to\Hh^{1}(M_1)\to\Hh^{1}(M_2)
\to\Hh^{1}(M_3)\to\Hh^0(M_1),
\]
with $\Hh^1\cong\Hh^{-1}$. If four of its six terms are finite, so are
the remaining two, and the alternating product of the orders around an
exact cycle of finite groups is $1$.

(ii) For finite $M$, the exact sequences
\[
0\to M^G\to M\xrightarrow{\ \Delta\ }M\to M/\Delta M\to0,
\qquad
0\to\ker N_G\to M\to N_GM\to0
\]
give $|M^G|=|M/\Delta M|$ and $|M|=|\ker N_G|\,|N_GM|$. Hence
\[
|\Hh^0|\cdot|N_GM|
=|M^G|
=\frac{|M|}{|\Delta M|}
=\frac{|\ker N_G|\,|N_GM|}{|\Delta M|}
=|\Hh^{-1}|\cdot|N_GM|,
\]
and therefore $h_G(M)=1$.

(iii) This is the special case of (i) for a split exact sequence.
\end{proof}

\begin{proposition}\label{prop:herbrand-perm}
Let $H\le G$. Then $h_G(\Z[G/H])=|H|$. More generally, for a finite
$G$-set $S$,
\[
h_G(\Z[S])=\prod_{O\in G\backslash S}|G_O|,
\]
where $|G_O|$ is the order of the stabiliser of any point of $O$.
\end{proposition}

\begin{proof}
By Proposition~\ref{prop:orbit-tate} with $R=\Z$,
$\Hh^0(G,\Z[G/H])=\Z/|H|\Z$ and $\Hh^{-1}(G,\Z[G/H])=\Z[|H|]=0$.
Multiplicativity over orbits gives the general formula.
\end{proof}

\begin{example}[Units]\label{ex:units-herbrand}
Let $L/K$ be a cyclic extension of number fields of degree $n$ with
group $G$. Dirichlet's unit theorem shows that $E_L=\Oc_L^\times$ is
finitely generated, so its Tate groups, being finitely generated and
killed by $n$, are finite. Herbrand's theorem
\cite[Ch.~IX]{Lang94}, \cite[Ch.~IX, \S1]{CasselsFrohlich} gives
\[
h_G(E_L)=\frac1n\prod_{v\mid\infty}n_v,
\]
where $v$ runs over the archimedean places of $K$ and $n_v=[L_w:K_v]$ is
the local degree. The product equals $2^{r}$, where $r$ is the number of
real places of $K$ that become complex in $L$. In particular
$h_G(E_L)=1/n$ when no real place ramifies, for instance when $K$ is
totally imaginary.
\end{example}

There is a useful formal parallel between the two numerical invariants
that have now appeared: the determinant of $I-T$ for a weighted
cyclic operator and the Herbrand quotient $h_G(M)$ of a
$\Z[G]$-module. They arise from different complexes and are not equal
in general, but both are multiplicative Euler characteristics built
from a cyclic action.

Let $T$ be an endomorphism of a finite-dimensional vector space $V$.
Associated with $T$ is the two-term complex
\[
C_T^\bullet:
\qquad
0\longrightarrow V
\xrightarrow{\,I-T\,}
V
\longrightarrow0,
\]
concentrated in degrees $0$ and $1$. This complex is acyclic precisely
when $I-T$ is invertible, equivalently when $1$ is not an eigenvalue
of $T$, or
\[
\det(I-T)\neq0.
\]
On an integral lattice, the corresponding determinant measures the
index of $(I-T)\Lambda$ in $\Lambda$.
\begin{theorem}[Determinant--index formula]
\label{thm:det-index}
Let $\Lambda$ be a free abelian group of finite rank and let
$T\in\End_{\Z}(\Lambda)$. If
\[
\det(I-T)\neq0,
\]
then $I-T$ is injective on $\Lambda$, its cokernel is finite, and
\[
\bigl|\coker(I-T)\bigr|
=
|\det(I-T)|.
\]
\end{theorem}
\begin{proof}
Since $I-T$ becomes invertible after tensoring with $\Q$, it is
injective on $\Lambda$. By the Smith normal form there exist
unimodular matrices $P,Q$ such that
\[
P(I-T)Q
=
\diag(d_1,\dots,d_r),
\qquad
d_i\neq0.
\]
Consequently,
\[
\coker(I-T)
\cong
\bigoplus_{i=1}^r\Z/d_i\Z,
\]
and hence
\[
\bigl|\coker(I-T)\bigr|
=
\prod_{i=1}^r|d_i|
=
|\det(I-T)|.
\]
\end{proof}
For a two-term complex $C^\bullet$ with finite cohomology, define its
multiplicative Euler characteristic by
\[
\chi(C^\bullet)
=
\frac{|H^0(C^\bullet)|}{|H^1(C^\bullet)|}.
\]
Under the hypotheses of Theorem~\ref{thm:det-index}, the integral
complex
\[
C_{T,\Lambda}^\bullet:
\qquad
0\longrightarrow\Lambda
\xrightarrow{\,I-T\,}
\Lambda
\longrightarrow0
\]
has
\[
H^0(C_{T,\Lambda}^\bullet)=0,
\qquad
H^1(C_{T,\Lambda}^\bullet)=\coker(I-T),
\]
and therefore
\[
\chi(C_{T,\Lambda}^\bullet)
=
|\det(I-T)|^{-1}.
\]
With the opposite choice of parity, the reciprocal convention gives
$|\det(I-T)|$ itself.

For weighted cyclic operators this Euler characteristic admits the
same orbitwise decomposition as the characteristic polynomial.

\begin{theorem}[Orbitwise determinant Euler formula]
\label{thm:orbit-euler}
Let $T=u\sigma$ be a weighted cyclic operator on $\Z[S]$, with
integral nonzero weights, and let
\[
W_O=\Nm_O(u)
\]
be the product of the weights around an orbit $O$. If
\[
W_O\neq1
\]
for every orbit, then
\[
\bigl|
\coker(I-T:\Z[S]\to\Z[S])
\bigr|
=
\prod_O|1-W_O|,
\]
and
\[
\chi(C_{T,\Z[S]}^\bullet)
=
\prod_O|1-W_O|^{-1}.
\]
If $W_O=1$ for some orbit, then $1$ is an eigenvalue of
$T|_{\Q[O]}$; consequently, the rational determinant complex is not
acyclic and the integral cohomology is not finite. This is precisely
the case in which the weighting on $O$ is gauge equivalent to the
unweighted cyclic shift, as in Theorem~\ref{thm:orbitH90}.
\end{theorem}
\begin{proof}
By Theorem~\ref{thm:OCP}, the characteristic polynomial of $T$ is
\[
\chi_T(X)
=
\prod_O\bigl(X^{|O|}-W_O\bigr).
\]
Evaluating at $X=1$ gives
\[
\det(I-T)
=
\prod_O(1-W_O).
\]
The result now follows from Theorem~\ref{thm:det-index}. If $W_O=1$,
then
\[
X^{|O|}-W_O
\]
vanishes at $X=1$, so $1$ is an eigenvalue on the corresponding
orbit block. The final assertion follows from
Theorem~\ref{thm:orbitH90}.
\end{proof}
We can now compare this determinant Euler characteristic with the
Herbrand quotient. Recall that one period of the Tate complex
\[
M\xrightarrow{\ \Delta\ }M
\xrightarrow{\ N_G\ }M,
\qquad
\Delta=\sigma-1,
\]
has multiplicative Euler characteristic
\[
h_G(M)
=
\frac{|\Hh^0(G,M)|}
     {|\Hh^{-1}(G,M)|},
\]
whenever the two Tate groups are finite. Thus the determinant complex
and the Tate complex produce formally parallel, but distinct,
multiplicative invariants.

\begin{theorem}[Determinant--Herbrand comparison]
\label{thm:comparison}
Let $T$ be an endomorphism of a lattice $\Lambda$ with
$\det(I-T)\neq0$, and let $M$ be a $\Z[G]$-module with finite Tate
groups. Then
\[
\chi(C_{T,\Lambda}^\bullet)
=
|\det(I-T)|^{-1},
\]
whereas
\[
h_G(M)
=
\frac{|\Hh^0(G,M)|}
     {|\Hh^{-1}(G,M)|}.
\]
Both invariants are multiplicative: the determinant Euler
characteristic under direct sums of operators, and the Herbrand
quotient in short exact sequences of $G$-modules.

For a weighted permutation module $\Z[S]$, both also factor
orbitwise:
\[
\chi(C_{T,\Z[S]}^\bullet)
=
\prod_O|1-\Nm_O(u)|^{-1},
\]
while
\[
h_G(\Z[S])
=
\prod_{O\in G\backslash S}|G_O|.
\]
No equality between these two invariants is asserted.
\end{theorem}
\begin{proof}
The determinant formula follows from
Theorem~\ref{thm:det-index}, while the formula for the Herbrand
quotient is its definition. Multiplicativity of the first follows
from
\[
I-(T_1\oplus T_2)
=
(I-T_1)\oplus(I-T_2),
\]
and multiplicativity of the second from
Theorem~\ref{thm:herbrand-mult}. The orbitwise formulas are
Theorem~\ref{thm:orbit-euler} and
Proposition~\ref{prop:herbrand-perm}.
\end{proof}
The analogy is therefore structural rather than numerical. The
scalar
\[
\Nm_O(u)
\]
is the multiplicative accumulation of the weights around an orbit,
whereas
\[
N_G=1+\sigma+\cdots+\sigma^{m-1}
\]
is the group-ring norm acting on a $G$-module. These are not the same
operator. Nevertheless, they reflect the same cyclic mechanism. On
the weighted linear side, one circuit around an orbit produces
$\Nm_O(u)$, and the quantities
\[
1-\Nm_O(u)
\]
control $\det(I-T)$. On the cohomological side, the operators
\[
\Delta=\sigma-1,
\qquad
N_G=1+\sigma+\cdots+\sigma^{m-1}
\]
control the Tate groups and hence the Herbrand quotient.

Hilbert's Theorem~90 lies naturally between these two descriptions:
a norm-one condition on the multiplicative side is equivalent to the
triviality of the corresponding cohomology class. The parallel
should not, however, be interpreted as an identity between a
$g$-circulant determinant and an arithmetic Herbrand quotient. Such
an identity would require an additional construction identifying the
relevant determinant lines, and no such identification is needed
here.

\section{Arithmetic Tate cohomology, ambiguous classes, and capitulation}
\label{sec:arith}

Let $L/K$ be a cyclic extension of number fields with
\[
G=\Gal(L/K)=\langle\sigma\rangle,
\qquad
|G|=n.
\]
The two operators
\[
\Delta=\sigma-1,
\qquad
N_G=1+\sigma+\cdots+\sigma^{n-1}
\]
act on the standard arithmetic $G$-modules attached to $L$: the
multiplicative group $L^\times$, the unit group
\[
E_L=\Oc_L^\times,
\]
the group $I_L$ of fractional ideals, the subgroup $P_L$ of principal
fractional ideals, and the class group
\[
\Cl(L)=I_L/P_L.
\]
The exact sequences
\begin{equation}\label{eq:arith-ses}
1\longrightarrow E_L
\longrightarrow L^\times
\longrightarrow P_L
\longrightarrow1
\end{equation}
and
\begin{equation}\label{eq:arith-ses-class}
1\longrightarrow P_L
\longrightarrow I_L
\longrightarrow\Cl(L)
\longrightarrow1
\end{equation}
connect the corresponding Tate cohomology groups and provide the
cohomological framework for norm defects, ambiguous classes, and
capitulation; see \cite{Marcus,Neukirch,Milne}.

\subsection{Units, ideals, and class groups}

The fixed points of the unit group are
\[
E_L^G=E_K.
\]
Indeed, an element of $L^\times$ fixed by $G$ belongs to $K^\times$,
and an element of $K^\times$ that is a unit in $\Oc_L$ is already a
unit in $\Oc_K$. Since the group-ring norm on $L^\times$ is the field
norm, we obtain
\[
\Hh^0(G,E_L)
=
E_K/\Nm_{L/K}(E_L).
\]
Thus $\Hh^0(G,E_L)$ measures the defect of surjectivity of the
norm on units. Its order is finite, and by Example~\ref{ex:units-herbrand} the
Herbrand quotient gives
\[
|\Hh^0(G,E_L)|
=
h_G(E_L)\,
|\Hh^{-1}(G,E_L)|.
\]

The ideal group has a different but particularly transparent
structure. For each prime $\mathfrak p$ of $K$, choose a prime
$\mathfrak P$ of $L$ above $\mathfrak p$, and let
$G_{\mathfrak P}\leq G$ be its decomposition group. The primes of
$L$ above $\mathfrak p$ form a transitive $G$-set isomorphic to
\[
G/G_{\mathfrak P}.
\]
Hence, as a $G$-module,
\[
I_L
\cong
\bigoplus_{\mathfrak p}
\Z[G/G_{\mathfrak P}].
\]

\begin{proposition}\label{prop:ideals}
One has
\[
\Hh^{-1}(G,I_L)=0
\]
and
\[
\Hh^0(G,I_L)
\cong
\bigoplus_{\mathfrak p}
\Z/|G_{\mathfrak P}|\Z.
\]
In particular, if $L\neq K$, the latter group is infinite.
\end{proposition}

\begin{proof}
Apply Proposition~\ref{prop:orbit-tate} with $R=\Z$ to each orbit
of primes above $\mathfrak p$. This gives
\[
\Hh^{-1}
\bigl(G,\Z[G/G_{\mathfrak P}]\bigr)=0
\]
and
\[
\Hh^0
\bigl(G,\Z[G/G_{\mathfrak P}]\bigr)
\cong
\Z/|G_{\mathfrak P}|\Z.
\]
Taking the direct sum over $\mathfrak p$ proves the formulas.

If $L\neq K$, Chebotarev's density theorem gives infinitely many
unramified primes whose Frobenius element is nontrivial. For such
primes the decomposition group is nontrivial, so infinitely many
summands above are nonzero.
\end{proof}

Thus $I_L$ is an arithmetic permutation module, with stabilisers
given by decomposition groups. Notice that this permutation
structure records decomposition rather than ramification itself.
The ramification and residue degrees enter through the familiar
relations
\[
\mathfrak p\Oc_L
=
\prod_{\mathfrak P\mid\mathfrak p}
\mathfrak P^{e(\mathfrak P/\mathfrak p)}
\]
and
\[
\Nm_{L/K}(\mathfrak P)
=
\mathfrak p^{f(\mathfrak P/\mathfrak p)}.
\]

The two exact sequences in \eqref{eq:arith-ses} and
\eqref{eq:arith-ses-class} now transfer this information from units
and ideals to principal ideals and class groups.

\begin{proposition}\label{prop:Cl-PL}
There are exact sequences
\[
0
\longrightarrow
\Hh^{-1}(G,\Cl(L))
\longrightarrow
\Hh^0(G,P_L)
\longrightarrow
\Hh^0(G,I_L)
\]
and
\[
\Hh^0(G,I_L)
\longrightarrow
\Hh^0(G,\Cl(L))
\longrightarrow
\Hh^1(G,P_L)
\longrightarrow0.
\]
In particular,
\[
\Hh^{-1}(G,\Cl(L))
\cong
\ker\left(
\Hh^0(G,P_L)
\longrightarrow
\Hh^0(G,I_L)
\right).
\]
\end{proposition}

\begin{proof}
These are the corresponding segments of the long exact Tate
cohomology sequence associated with
\[
1\longrightarrow P_L
\longrightarrow I_L
\longrightarrow\Cl(L)
\longrightarrow1,
\]
using
\[
\Hh^{-1}(G,I_L)
=
\Hh^1(G,I_L)
=
0.
\]
\end{proof}

Hilbert's Theorem~90 gives the analogous relation between units and
principal ideals.

\begin{proposition}\label{prop:EL-PL}
There is an exact sequence
\[
1
\longrightarrow
\Hh^{-1}(G,P_L)
\longrightarrow
\Hh^0(G,E_L)
\longrightarrow
\Hh^0(G,L^\times).
\]
\end{proposition}

\begin{proof}
This is a segment of the long exact Tate cohomology sequence attached
to
\[
1\longrightarrow E_L
\longrightarrow L^\times
\longrightarrow P_L
\longrightarrow1,
\]
together with Hilbert's Theorem~90,
\[
\Hh^{-1}(G,L^\times)=1.
\]
\end{proof}

At this point it is useful to distinguish several norm operations
that have appeared throughout the preceding sections. For a weighted
orbit $O$,
\[
\Nm_O(u)=\prod_{x\in O}u(x)
\]
is the product of the weights around the orbit and governs the
weighted characteristic polynomial. On $L^\times$, the group-ring
norm becomes the field norm
\[
\Nm_{L/K}(x)
=
\prod_{\tau\in G}\tau(x).
\]
On an arbitrary additive $G$-module, by contrast, the group-ring
norm is the operator
\[
N_G
=
\sum_{\tau\in G}\tau.
\]
Together with $\Delta=\sigma-1$, it defines the Tate complex.

For ideals and ideal classes there is in addition the arithmetic
norm
\[
\Nm_{L/K}\colon\Cl(L)\longrightarrow\Cl(K).
\]
It should not be confused with the endomorphism $N_G$ of
$\Cl(L)$. The relation between these two maps is precisely where
capitulation enters.

\subsection{Ambiguous classes, capitulation, and the principal genus}

The group
\[
\Cl(L)^G
\]
is the group of ambiguous ideal classes, and Tate cohomology gives
\[
\Hh^0(G,\Cl(L))
=
\frac{\Cl(L)^G}{N_G\Cl(L)}.
\]
Its order is closely related to ramification and to the failure of
units of $K$ to be norms from $L$.

\begin{theorem}[Ambiguous class number formula, Chevalley]
\label{thm:ambiguous}
Let $L/K$ be a cyclic extension of number fields. Then
\[
|\Cl(L)^G|
=
|\Cl(K)|
\frac{\prod_v e_v}
{[L:K]\,
 [E_K:E_K\cap\Nm_{L/K}(L^\times)]},
\]
where $v$ runs over all finite and infinite places of $K$, and $e_v$
is the corresponding ramification index. For a real place that
becomes complex in $L$, one takes $e_v=2$.
\end{theorem}

For proofs see \cite{Lemmermeyer13} and
\cite[Ch.~IX]{Lang94}. Notice that
\[
E_K\cap\Nm_{L/K}(L^\times)
\]
consists of units that are norms of elements of $L^\times$, not
necessarily norms of units of $L$. The ambiguous class number
formula thus brings together the three arithmetic ingredients already
visible in the Tate complex: units, ideal classes, and ramification.

To compare the group-ring norm with the arithmetic norm, let
\[
j=j_{L/K}\colon\Cl(K)\longrightarrow\Cl(L)
\]
be extension of ideal classes,
\[
[\mathfrak a]
\longmapsto
[\mathfrak a\Oc_L].
\]
Its kernel
\[
\ker j_{L/K}
\]
is the capitulation kernel.

For every fractional ideal $\mathfrak A$ of $L$,
\[
(\Nm_{L/K}\mathfrak A)\Oc_L
=
\prod_{\tau\in G}\tau(\mathfrak A).
\]
Passing to ideal classes gives the fundamental factorisation
\begin{equation}\label{eq:NG-factor}
N_G
=
j_{L/K}\circ\Nm_{L/K}
\qquad
\text{on }\Cl(L).
\end{equation}
The distinction of targets is essential: the arithmetic norm
$\Nm_{L/K}(\mathfrak A)$ is an ideal of $K$, whereas
$\prod_{\tau\in G}\tau(\mathfrak A)$ is an ideal of $L$. It follows in particular that
\[
\ker\Nm_{L/K}
\subseteq
\ker N_G,
\]
and more precisely
\[
\ker N_G
=
\Nm_{L/K}^{-1}(\ker j_{L/K}).
\]

\begin{proposition}\label{prop:two-kernels}
The arithmetic norm induces an exact sequence
\[
1
\longrightarrow
\ker\Nm_{L/K}
\longrightarrow
\ker N_G
\xrightarrow{\ \Nm_{L/K}\ }
\ker j_{L/K}\cap\im\Nm_{L/K}
\longrightarrow1.
\]
\end{proposition}

\begin{proof}
If $c\in\ker N_G$, then \eqref{eq:NG-factor} gives
\[
j_{L/K}(\Nm_{L/K}c)=1,
\]
so
\[
\Nm_{L/K}c
\in
\ker j_{L/K}\cap\im\Nm_{L/K}.
\]
Conversely, if
\[
x=\Nm_{L/K}(c)\in\ker j_{L/K},
\]
then
\[
N_G(c)
=
j_{L/K}(x)
=
1.
\]
The kernel of the induced norm map is plainly
$\ker\Nm_{L/K}$.
\end{proof}

Thus a class may be annihilated by the group-ring norm for two
different reasons: either its arithmetic norm is trivial, or its
arithmetic norm is a nontrivial class of $K$ that capitulates in
$L$. This distinction is fundamental when Tate cohomology is applied
to ideal class groups.

For cyclic unramified extensions, capitulation cannot disappear.

\begin{theorem}[Hilbert's Theorem~94]\label{thm:H94}
Let $L/K$ be a cyclic extension unramified at all places. Then
\[
[L:K]\mid|\ker j_{L/K}|.
\]
In particular, if $L\neq K$, some nontrivial ideal class of $K$
capitulates in $L$.
\end{theorem}

For Hilbert's Theorem~94 and its relation to capitulation, see
\cite{Miyake,Suzuki,CasselsFrohlich}.

The same norm structure leads to the principal genus. Let
$C_{\mathrm{gen}}\subseteq\Cl(L)$ denote the principal genus
associated with the cyclic extension $L/K$. The principal genus
theorem identifies it with
\[
C_{\mathrm{gen}}
=
\Cl(L)^{1-\sigma}
=
\{c/\sigma(c):c\in\Cl(L)\}.
\]
In arithmetic terms, membership in the principal genus is described
by local norm conditions; see \cite{Lemmermeyer13}. In Tate
cohomology this gives
\begin{equation}\label{eq:genus-tate}
\Hh^{-1}(G,\Cl(L))
=
\frac{\ker N_G}{C_{\mathrm{gen}}}.
\end{equation}
Thus $\Hh^{-1}(G,\Cl(L))$ measures the discrepancy between
classes annihilated by the group-ring norm and those accounted for
by the principal genus.

The unramified case is especially transparent. If $L/K$ is cyclic
and unramified at all places, the principal genus theorem gives
Furtw\"angler's identity
\[
\ker\left(
\Nm_{L/K}\colon\Cl(L)\longrightarrow\Cl(K)
\right)
=
\Cl(L)^{1-\sigma}.
\]
This is the ideal-class analogue of the Hilbert's Theorem~90 identity
\[
\ker\left(
\Nm_{L/K}\colon L^\times\longrightarrow K^\times
\right)
=
(L^\times)^{1-\sigma}.
\]
The analogy is exact at the level of the arithmetic norm, but there
is an additional phenomenon for ideal classes: the group-ring norm
factors through the extension map $j_{L/K}$, and hence detects
capitulation.

Combining \eqref{eq:genus-tate},
Furtw\"angler's identity, and Proposition~\ref{prop:two-kernels}
gives the precise cohomological form of this discrepancy.

\begin{theorem}\label{thm:capitulation-tate}
Let $L/K$ be cyclic and unramified. Then
\[
\Hh^{-1}(G,\Cl(L))
\cong
\ker j_{L/K}\cap\im\Nm_{L/K}.
\]
In particular,
\[
\Hh^{-1}(G,\Cl(L))=0
\]
if and only if no nontrivial class in the image of the arithmetic
norm capitulates in $L$.
\end{theorem}

\begin{proof}
By \eqref{eq:genus-tate} and Furtw\"angler's identity,
\[
\Hh^{-1}(G,\Cl(L))
=
\frac{\ker N_G}{\ker\Nm_{L/K}}.
\]
Proposition~\ref{prop:two-kernels} identifies the latter quotient
with
\[
\ker j_{L/K}\cap\im\Nm_{L/K},
\]
as claimed.
\end{proof}

\begin{remark}
The distinction between the arithmetic norm and the group-ring norm
is essential. Furtw\"angler's identity concerns
\[
\Nm_{L/K}\colon\Cl(L)\longrightarrow\Cl(K),
\]
whereas $\Hh^{-1}(G,\Cl(L))$ is defined using the endomorphism
$N_G$ of $\Cl(L)$. Thus
\[
\ker\Nm_{L/K}
=
\Cl(L)^{1-\sigma}
\]
does not by itself imply
\[
\Hh^{-1}(G,\Cl(L))=0.
\]
Theorem~\ref{thm:capitulation-tate} shows that the discrepancy is
measured precisely by the classes that both lie in the image of the
arithmetic norm and capitulate in $L$. Hilbert's Theorem~94 ensures
that
\[
\ker j_{L/K}\neq1
\]
for every nontrivial cyclic unramified extension, but it does not by
itself imply that a nontrivial capitulating class lies in
$\im\Nm_{L/K}$.
\end{remark}

When $[L:K]=2$, this picture specializes to classical genus theory.
The two operators become
\[
1-\sigma
\qquad\text{and}\qquad
1+\sigma,
\]
with
\[
(1-\sigma)(1+\sigma)=0.
\]
The principal genus is
\[
\Cl(L)^{1-\sigma},
\]
and the complementary quotient carries the genus characters. This
places Gauss's genus theory, Hilbert's theory of norm residues, and
Furtw\"angler's principal genus theorem within the same cyclic
cohomological framework. Their historical development toward Artin
reciprocity should, however, be understood as a progression of ideas
rather than as a chain of formal deductions.

\section{Reciprocity, towers, and concluding perspectives}
\label{sec:reciprocity}

Let $L/K$ be a cyclic extension with $G=\Gal(L/K)=\langle\sigma\rangle$.
Hilbert's Theorem~90 identifies the first cohomology of $L^\times$ with a
norm kernel modulo coboundaries and asserts its vanishing:
\[
H^1(G,L^\times)
=
\frac{\ker\Nm_{L/K}}{(L^\times)^{1-\sigma}}
=
1.
\]
By periodicity, degree two is governed instead by a norm quotient:
\[
H^2(G,L^\times)\cong\Hh^0(G,L^\times)=K^\times/\Nm_{L/K}(L^\times).
\]
By Proposition~\ref{prop:cyclic-basic}(ii)--(iii), this group is
identified with the relative Brauer group
$\Br(L/K)=\ker\bigl(\Br(K)\to\Br(L)\bigr)$, the class of $a$ being
represented by the cyclic algebra $(L/K,\sigma,a)$, which is split if and
only if $a\in\Nm_{L/K}(L^\times)$. Thus the passage from degree one to
degree two replaces a norm kernel by a norm quotient: Hilbert's
Theorem~90 controls the former, while the relative Brauer group is
described by the latter.

For number fields the corresponding global structure is carried by the
id\`ele class group. Let $L/K$ be a finite Galois extension of number
fields with group $G$, and let $C_L$ denote the id\`ele class group of
$L$, so that $C_L^G=C_K$. Global class field theory provides a
fundamental class
\[
u_{L/K}\in H^2(G,C_L).
\]

\begin{theorem}[Tate--Nakayama]\label{thm:TN}
Cup product with the fundamental class induces isomorphisms
\[
\Hh^q(G,\Z)\xrightarrow{\ \smile u_{L/K}\ }\Hh^{q+2}(G,C_L),
\qquad q\in\Z.
\]
\end{theorem}

See \cite{TateGCFT,NSW}. Taking $q=-2$ gives
\[
\Hh^{-2}(G,\Z)\cong\Hh^0(G,C_L)=C_K/\Nm_{L/K}C_L .
\]
For every finite group one has canonically
\[
\Hh^{-2}(G,\Z)=H_1(G,\Z)\cong G^{\mathrm{ab}},
\]
so that Theorem~\ref{thm:TN} yields an isomorphism
\[
C_K/\Nm_{L/K}C_L\cong G^{\mathrm{ab}}.
\]
When $G$ is cyclic, $G^{\mathrm{ab}}=G$, and this is the cohomological
form of the reciprocity law.

\begin{theorem}[Artin reciprocity]\label{thm:Artin}
Let $L/K$ be a finite abelian extension of number fields. The global Artin
map induces an isomorphism
\[
C_K/\Nm_{L/K}C_L\xrightarrow{\ \sim\ }\Gal(L/K),
\]
which coincides with the inverse of the Tate--Nakayama isomorphism for
$q=-2$, up to the sign convention fixed for the fundamental class.
\end{theorem}

See \cite{TateGCFT,ArtinTate,Neukirch}. There is consequently a precise
formal parallel between two norm quotients. At the level of the
multiplicative group,
\[
K^\times/\Nm_{L/K}(L^\times)
\]
describes the relative Brauer group, and hence the cyclic algebras split
by $L$; at the level of id\`ele classes,
\[
C_K/\Nm_{L/K}C_L
\]
describes the Galois group of $L/K$ through Artin reciprocity. These are
different constructions, but in each case the arithmetic invariant is a
quotient by a norm subgroup.

For everywhere unramified abelian extensions, the same principle passes
to ideal classes. Let $H_K$ be the Hilbert class field of $K$, the maximal
abelian extension of $K$ unramified at all places, including the infinite
ones. Artin reciprocity gives
\[
\Cl(K)\cong\Gal(H_K/K),
\]
and a cyclic unramified extension $K\subseteq L\subseteq H_K$ corresponds
to a subgroup of $\Cl(K)$ whose quotient is isomorphic to $\Gal(L/K)$.
This is the class-field-theoretic counterpart of the norm and capitulation
phenomena of Section~\ref{sec:arith}.

The preceding theory concerns a single cyclic action. Passing to a
compatible tower raises a natural question, which already has an
elementary orbit-theoretic formulation. Let $p$ be an odd prime and let $g$
be a primitive root modulo $p^2$; it is then a primitive root modulo
$p^{k}$ for every $k\ge1$. Put
\[
S_r=\Z/p^{r+1}\Z,
\qquad
\sigma_r(k)=gk,
\qquad r\ge0,
\]
and let $\pi_r\colon S_{r+1}\to S_r$ be reduction modulo $p^{r+1}$. Then
$\pi_r\circ\sigma_{r+1}=\sigma_r\circ\pi_r$, so the $S_r$ form a
compatible tower of cyclic actions. Besides the fixed point $\{0\}$, the
orbits of $\sigma_r$ are the sets
\[
p^j(\Z/p^{r+1}\Z)^\times,
\qquad 0\le j\le r,
\]
of elements of exact $p$-adic valuation $j$, and the orbit indexed by $j$
has length $\varphi(p^{r+1-j})$.

\begin{proposition}\label{prop:lift}
Let $\pi\colon S'\to S$ be an equivariant map of finite $G$-sets, where
$G=\langle\sigma\rangle$ is cyclic, and let $O'\subseteq S'$ be an orbit.
Then $O=\pi(O')$ is an orbit, $|O|$ divides $|O'|$, and every fibre of
$\pi|_{O'}\colon O'\to O$ has exactly $|O'|/|O|$ elements. If a weight on
$O'$ is pulled back from a weight $u$ on $O$, that is $u'=u\circ\pi$, then
\[
\Nm_{O'}(u')=\Nm_O(u)^{|O'|/|O|}.
\]
\end{proposition}

\begin{proof}
Equivariance gives $\pi(\sigma^jx')=\sigma^j\pi(x')$, so $\pi(O')$ is the
orbit $O$ of $\pi(x')$. For $x\in O$, the bijection $\sigma$ of $O'$
carries $\pi^{-1}(x)\cap O'$ into $\pi^{-1}(\sigma x)\cap O'$, and
$\sigma^{-1}$ carries it back; hence all fibres over points of the single
orbit $O$ have the same cardinality $e$. Counting gives $|O'|=e|O|$, so
$|O|\mid|O'|$ and $e=|O'|/|O|$. Finally, if $u'=u\circ\pi$, then grouping
the factors of $\Nm_{O'}(u')$ according to the fibres gives
\[
\Nm_{O'}(u')=\prod_{x'\in O'}u(\pi(x'))=\prod_{x\in O}u(x)^{e}
=\Nm_O(u)^{|O'|/|O|}.
\]
\end{proof}

Thus, if the weights satisfy $u_{r+1}=u_r\circ\pi_r$, then for every
orbit $O'\subseteq S_{r+1}$ lying over $O=\pi_r(O')\subseteq S_r$,
\[
1-\Nm_{O'}(u_{r+1})=1-\Nm_O(u_r)^{|O'|/|O|},
\]
and by Theorem~\ref{thm:OCP}
\[
\det(I-T_{r+1})=\prod_{O'\subseteq S_{r+1}}
\Bigl(1-\Nm_{\pi_r(O')}(u_r)^{|O'|/|\pi_r(O')|}\Bigr).
\]
Determinant growth is therefore controlled by two pieces of data: the
evolution of the orbit decomposition and the evolution of the orbit
norms. The Fourier weights of cyclotomic $g$-circulants,
$u_r(k)=f(\zeta_{p^{r+1}}^k)$, do not in general satisfy this pull-back
relation, since the root of unity changes with the level; for them the
natural compatibility is given instead by the field norms
$\Nm_{\Q(\zeta_{p^{r+2}})/\Q(\zeta_{p^{r+1}})}$ between successive
cyclotomic layers. Pull-back compatibility of weights is a combinatorial
condition, whereas norm compatibility of cyclotomic elements is an
arithmetic one.

When all weights are integral and $\Nm_O(u_r)\neq1$ for every orbit,
Theorems~\ref{thm:det-index} and~\ref{thm:orbit-euler} give
\[
v_p\bigl(|\coker(I-T_r)|\bigr)
=
v_p\bigl(\det(I-T_r)\bigr)
=
\sum_{O\subseteq S_r}v_p\bigl(1-\Nm_O(u_r)\bigr).
\]
It is natural to ask whether there are arithmetic or algebraic families
for which this quantity eventually has the Iwasawa-type form
\[
v_p\bigl(\det(I-T_r)\bigr)=\mu_Tp^r+\lambda_Tr+\nu_T
\qquad(r\gg0).
\]
The constants $\mu_T,\lambda_T,\nu_T$, if they exist for a natural class
of towers, may be regarded as orbit-theoretic analogues of Iwasawa
invariants; no existence theorem is asserted here. The same question has
a cohomological form: for a compatible inverse system of $G_r$-modules
$(M_r)$, with $M_\infty=\varprojlim_rM_r$, one may ask whether the growth
of $\Hh^q(G_r,M_r)$, controlled by $\sigma_r-1$ and $N_{G_r}$, admits a
common asymptotic description with the determinant growth controlled by
the factors $1-\Nm_O(u_r)$. At present this is a program rather than a
theorem.

The results of the paper are organised by a single cyclic mechanism. A
cyclic action decomposes into orbits, and the product of the weights
around each orbit determines the corresponding factor:
\[
\chi_T(X)=\prod_O\bigl(X^{|O|}-\Nm_O(u)\bigr),
\qquad
\det(I-T)=\prod_O\bigl(1-\Nm_O(u)\bigr).
\]
For semilinear operators this product becomes a field norm and leads to
Hilbert's Theorem~90; in cyclic algebras it appears in the reduced
characteristic polynomial and the splitting criterion; and in Tate
cohomology the pair $\sigma-1$, $N_G$ organises norm kernels and norm
quotients, leading to Herbrand quotients, ambiguous classes,
capitulation, and reciprocity. These constructions are distinct, but
they are manifestations of the same accumulation over a complete orbit.

This returns us to the identity \eqref{eq:intro-identity} from which the
investigation began. It is the prime primitive-root case of the orbit
factorisation, evaluated at $X=1$
(Theorem~\ref{thm:prim-root} and Corollary~\ref{cor:intro-identity}),
rather than an isolated determinantal coincidence. Three directions
remain open: the extension of the orbit-norm formalism beyond cyclic
actions, where an orbit no longer yields a single companion block; the
construction of a natural complex relating determinant torsion to
arithmetic Euler characteristics, beyond the formal parallel of
Theorem~\ref{thm:comparison}; and the tower problem described above.


\end{document}